\documentclass[11pt]{amsart}
\usepackage[margin=1.1in]{geometry}
\usepackage{amsmath,amssymb,amsthm,mathrsfs}
\usepackage[shortlabels]{enumitem}
\usepackage{xcolor}
\usepackage[colorlinks=true,linkcolor=blue!60!black,citecolor=green!40!black,urlcolor=blue!60!black]{hyperref}
\hypersetup{pdftitle={The inverse theorem for the box norm along three dependent directions via the correspondence principle},pdfauthor={Tamar Ziegler}}

\numberwithin{equation}{section}
\newtheorem{theorem}{Theorem}[section]
\newtheorem{proposition}[theorem]{Proposition}
\newtheorem{lemma}[theorem]{Lemma}
\newtheorem{corollary}[theorem]{Corollary}

\theoremstyle{definition}
\newtheorem{definition}[theorem]{Definition}

\newtheorem{construction}[theorem]{Construction}
\theoremstyle{remark}
\newtheorem{remark}[theorem]{Remark}

\newcommand{\T}{\mathbb T}
\newcommand{\F}{\mathbb F}
\newcommand{\Z}{\mathbb Z}
\newcommand{\R}{\mathbb R}
\newcommand{\C}{\mathbb C}
\newcommand{\N}{\mathbb N}
\newcommand{\E}{\mathbb E}
\newcommand{\D}{\mathbb D}
\newcommand{\cI}{\mathcal I}
\newcommand{\cj}{\mathsf C}
\newcommand{\cD}{\mathcal D}
\newcommand{\cY}{\mathcal Y}
\newcommand{\tn}[1]{|\!|\!|#1|\!|\!|}
\DeclareMathOperator{\Alt}{Alt}
\DeclareMathOperator{\rad}{rad}
\DeclareMathOperator{\tr}{tr}
\newcommand{\e}{e}
\newcommand{\id}{\mathrm{id}}
\newcommand{\eps}{\varepsilon}
\newcommand{\Fo}{\F_p^{\omega}}
\newcommand{\bv}{\mathbf{v}}
\newcommand{\bn}[1]{\|#1\|_{\square}}
\newcommand{\bnd}[2]{\|#1\|_{#2}}
\newcommand{\sP}{\mathscr{P}}
\newcommand{\sL}{\mathscr{L}}
\newcommand{\sE}{\mathscr{E}}
\newcommand{\sT}{\mathscr{T}}
\newcommand{\sff}{\mathsf{f}}
\newcommand{\bOm}{\boldsymbol{\Omega}}
\newcommand{\rr}{\mathsf{r}}
\DeclareMathOperator{\dep}{dp}
\newcommand{\HS}{\mathrm{HS}}
\newcommand{\Heis}{\mathsf H}
\newcommand{\fr}{\mathfrak{F}}

\begin{document}

\title[The inverse theorem for the box norm along three dependent directions]{The inverse theorem for the box norm along three dependent directions via the correspondence principle}

\author{Tamar Ziegler}
\address{Einstein Institute of Mathematics, The Hebrew University of Jerusalem, Jerusalem, Israel}
\email{tamar.ziegler@mail.huji.ac.il}
\address{Institute for Theoretical Studies, ETH Zurich, Zurich, Switzerland}
\email{tamar.ziegler@eth-its.ethz.ch}
\thanks{The author was supported by ERC grant DyAddAlg (101199203).}

\date{November 2026}

\begin{abstract}
Let $p$ be a prime. We give a new proof of the inverse theorem for the box norm along the directions $(1,0)$, $(0,1)$ and $(1,-1)$ on $\F_p^n\times\F_p^n$. 
The theorem asserts that a function bounded by one with box norm at least $\delta$ correlates, by at least $\eps(p,\delta)>0$, with a box phase $a(x)b(y)c(x+y)\e(B(x,y))$, 
where $a,b,c$ are functions of modulus one and $B$ is bilinear. It was first proved by Astra by a finitary argument. We deduce it from the inverse theorem for pairwise 
quasirandom systems of the companion paper \cite{partI}, by a variant of the correspondence principle of Tao and Ziegler, together with a proof of the corresponding $99\%$ inverse theorem. 
The new ingredient is that the alphabet of the correspondence is closed under the witnesses of the elementary inverse theorem for two directions. Hence the limit systems are 
pairwise quasirandom. Closing the alphabet under the analogous witnesses for more general families of subgroups, we obtain ergodic actions of $(\F_p^\omega)^k$ which satisfy the 
quasirandomness hypothesis of \cite{partI} for a given frame of directions.
\end{abstract}

\maketitle
\setcounter{tocdepth}{1}
\tableofcontents
\section{Introduction}\label{sec:intro}
Counting configurations in large subsets of Abelian groups is one of the central themes of additive combinatorics. Since the work of Gowers on Szemer\'edi's theorem \cite{Go01}, the main tool has been the study of the properties of a norm which controls the number of copies of a given configuration. For arithmetic progressions of length $k+1$ this is the Gowers norm $U^k$, and the functions with large $U^k$ norm are described by an \emph{inverse theorem}. Over $\F_p^n$ the inverse theorem for the Gowers norms was proved by Bergelson, Tao and the author \cite{BTZ10,TZ10,TZ12}, and the proof went through ergodic theory. An inverse theorem for the uniformity seminorms of actions of $\F_p^\omega$ \cite{BTZ10} was transferred to the finite setting by a correspondence principle \cite{TZ10}, in the spirit of Furstenberg's ergodic proof of Szemer\'edi's theorem \cite{Fu77}.

In two dimensions the controlling norms are box norms along several directions. For the corners $(x,y)$, $(x+d,y)$, $(x,y+d)$ two directions suffice, and the inverse theorem for a box norm along two directions is elementary. For the squares the situation is different. Let $p$ be a prime, $V_n:=\F_p^n$ and $W_n:=V_n\times V_n$. For a finite set $A$ we write $\E_{a\in A}:=|A|^{-1}\sum_{a\in A}$, and for $f\colon W_n\to\C$ and $w\in W_n$ we write $\Delta_wf(z):=f(z+w)\,\overline{f(z)}$. For the squares $(x,y)$, $(x+d,y)$, $(x,y+d)$, $(x+d,y+d)$ in $W_n$ the relevant norm is the box norm along the three directions $(1,0)$, $(0,1)$ and $(1,-1)$,
\begin{equation}\label{eq:combnorm}
\|f\|_\square:=\Big(\E_{z\in W_n}\,\E_{g,h,k\in V_n}\,\Delta_{(g,0)}\Delta_{(0,h)}\Delta_{(k,-k)}f(z)\Big)^{1/8}.
\end{equation}
Indeed, each function in an average over the squares is controlled either by this norm or by the box norm along $(1,0)$, $(0,1)$ and $(1,1)$, which becomes $\|\cdot\|_\square$ after the substitution $(x,y)\mapsto(x,-y)$ \cite[\S1.2]{partI}. Thus $\|\cdot\|_\square$ plays for the squares the role that the Gowers norms play for arithmetic progressions. The new feature is that the three directions are \emph{dependent}. Any two of them generate $W_n$. For related directional norms, see \cite{Mi23}, Peluse's work on L-shaped configurations \cite{Pe24}, and \cite[\S1.2]{partI}.

It is easy to see that the functions of modulus one and box norm one are obstructions. Among them are the products $a(x)\,b(y)\,c(x+y)$, whose factors are invariant under one of the three directions, and the phases $\e(B(x,y))$ with $B$ bilinear. Here $\T:=\R/\Z$, $\e(t):=e^{2\pi it}$ for $t\in\T$, and we identify $\F_p$ with the subgroup $\frac1p\Z/\Z$ of $\T$. A \emph{box phase} is a function
\[\phi(x,y)=a(x)\,b(y)\,c(x+y)\,\e(B(x,y)),\]
where $a,b,c\colon V_n\to S^1$ and $B\colon V_n\times V_n\to\F_p$ is bilinear. We write $\sP(W_n)$ for the set of box phases on $W_n$. A box phase has box norm one, and $|\E_{z\in W_n}f(z)\overline{\phi(z)}|\le\|f\|_\square$ for every $f$ and every box phase $\phi$ (Lemma~\ref{lem:phases}). The inverse question asks whether the box phases are the only obstructions. It was answered recently by Astra \cite{G55}, by a finitary argument.

\begin{theorem}[Inverse theorem for the box norm]\label{thm:comb}
Let $p$ be a prime and $0<\delta\le1$. There is $\eps=\eps(p,\delta)>0$ such that for every $n\ge1$ and every $f\colon\F_p^n\times\F_p^n\to\C$ with $|f|\le1$ and $\|f\|_\square\ge\delta$ there is a box phase $\phi$ on $\F_p^n\times\F_p^n$ with
\[\big|\E_{x,y\in\F_p^n}f(x,y)\,\overline{\phi(x,y)}\big|\ge\eps .\]
\end{theorem}

The factor $\e(B(x,y))$ cannot be omitted. Indeed, if $B-B^{\mathrm t}$ has rank $2m$, then $\e(B(x,y))$ has box norm one, but its correlation with every product $a(x)\,b(y)\,c(x+y)$ of functions bounded by one is at most $p^{-m/2}$ (Proposition~\ref{prop:heis}).

In this paper we give a second proof of Theorem~\ref{thm:comb}, along the route which led to the inverse theorem for the Gowers norms over $\F_p^n$. We deduce it by a correspondence principle from an ergodic inverse theorem, which is proved in the companion paper \cite{partI}, in the same way that the inverse theorem for the Gowers norms was deduced in \cite{TZ10} from its ergodic counterpart \cite{BTZ10}. Like other proofs based on the correspondence principle, our proof gives no explicit value of $\eps(p,\delta)$. An interpretation of Astra's proof is given in a forthcoming paper of Green, Leng and Peluse \cite{GLP}.

\subsection{The ergodic inverse theorem}\label{ssec:ergodicinverse}
Let $V$ be a countable vector space over $\F_p$ and $G:=V\oplus V$. A \emph{$G$-system} is a standard probability space $(X,\mu)$ with two commuting measure preserving actions $T=(T_g)_{g\in V}$ and $S=(S_h)_{h\in V}$ of $V$, so that $(g,h)\mapsto T_gS_h$ is an action of $G$. We put $R_g:=T_gS_{-g}$, and we identify $T$, $S$ and $R$ with the subgroups $V\oplus0$, $0\oplus V$ and $\{(g,-g):g\in V\}$ of $G$, the three \emph{directions}. The letter $D$ denotes one of them, and $D_g$ denotes $T_g$, $S_g$ or $R_g$ accordingly. The guiding example is the \emph{finite model}: $V=V_n$, $X=W_n$ with the uniform measure, $T_g(x,y)=(x+g,y)$ and $S_h(x,y)=(x,y+h)$.

Let a countable abelian group $\Gamma$ act on $(X,\mu)$ by measure preserving maps. For a subgroup $H\le\Gamma$ we write $\cI(H)$ for the $\sigma$-algebra of the $H$-invariant sets, and for a direction $D$ of a $G$-system we write $Y_D:=\cI(D)$ for its \emph{invariant factor}. In the finite model the $Y_S$-, $Y_T$- and $Y_R$-measurable functions are the functions of $x$, of $y$ and of $x+y$. For subgroups $H_1,\dots,H_d\le\Gamma$ and $f\in L^\infty(\mu)$, the \emph{box seminorm} \cite{Ho09,TZ16} is defined by $\tn f_{H_1}:=\|\E(f\mid\cI(H_1))\|_{L^2(\mu)}$ and
\begin{equation}\label{eq:boxrec}
\tn f^{2^d}_{H_1,\dots,H_d}:=\lim_{n\to\infty}\E_{h\in\Phi_n}\tn{\Delta_hf}^{2^{d-1}}_{H_1,\dots,H_{d-1}}\qquad(d\ge2),
\end{equation}
where $(\Phi_n)$ is a F{\o}lner sequence of $H_d$ and $\Delta_hf:=(f\circ h)\,\overline f$. There is a factor $Z_{H_1,\dots,H_d}(X)$ of $X$, the \emph{box factor}, such that $\tn f_{H_1,\dots,H_d}=0$ if and only if $\E(f\mid Z_{H_1,\dots,H_d}(X))=0$ (Proposition~\ref{prop:TZ}). For the finite model, $\tn f_{T,S,R}=\|f\|_\square$ (Lemma~\ref{lem:box-basic}). The box factor $Z_{H,H'}(X)$ always contains $\cI(H)\vee\cI(H')$, and $X$ is called \emph{$(H,H')$-quasirandom}, or \emph{$(H,H')$-QR}, if $Z_{H,H'}(X)=\cI(H)\vee\cI(H')$ \cite[\S1.3]{partI}. Host \cite{Ho09} calls such systems \emph{magic}. The results of \cite{partI} concern $G$-systems which satisfy the following two hypotheses.
\begin{itemize}[leftmargin=3.2em]
\item[\textup{(E)}] The action of $G$ on $X$ is ergodic.
\item[\textup{(Z)}] $X$ is \emph{pairwise quasirandom}, that is,
\[Z_{T,S}(X)=Y_S\vee Y_T,\qquad Z_{S,R}(X)=Y_S\vee Y_R,\qquad Z_{R,T}(X)=Y_R\vee Y_T.\]
\end{itemize}
Hypothesis (Z) fails for general systems \cite[\S1.4]{partI}.

\begin{theorem}{\cite[Theorem~1.1]{partI}}][\label{thm:mainfull}
Let $V$ be a countable vector space over $\F_p$, let $X$ be a $G$-system which satisfies \textup{(E)} and \textup{(Z)}, and let $f\in L^\infty(\mu)$. Then $\tn f_{T,S,R}>0$ if and only if there is a measurable $\Psi\colon X\to S^1$ with $\Delta_{T_g}\Delta_{S_h}\Delta_{R_k}\Psi=1$ for all $g,h,k\in V$ and $\int_Xf\,\overline\Psi\,d\mu\ne0$.
\end{theorem}

The functions $\Psi$ in Theorem~\ref{thm:mainfull} are the \emph{exact functions}. They are the functions of modulus one and box seminorm one \cite[Lemma~3.1]{partI}, and in the finite model they are the box phases (Theorem~\ref{thm:99}(ii)). For a finite system Theorem~\ref{thm:mainfull} has no content, since every non-zero function on $W_n$ has positive box norm and correlates with some box phase. Its content in the finite setting is quantitative, and we extract it by a correspondence principle.

\subsection{Outline of the proof}\label{ssec:outline}
The proof follows the outline in \cite[\S1.7]{partI}, and it is by contradiction. Suppose that $f_j\colon W_{n_j}\to\C$ are bounded by one and satisfy $\|f_j\|_\square\ge\delta$, but correlate with no box phase by more than $1/j$. Random sampling along subspaces at scales which depend only on $p$ \cite[\S3]{TZ10} encodes the $f_j$, together with countably many auxiliary functions, as $G$-invariant measures on a compact space. A vague limit of these measures along a subsequence $J$ is a $G$-system $X$, for $V=\F_p^\omega:=\bigoplus_{n\in\N}\F_p$, with a function $f_\infty$. As in \cite{TZ10}, $X$ is ergodic and $\tn{f_\infty}_{T,S,R}=\lim_{j\in J}\|f_j\|_\square\ge\delta$ (Lemmas~\ref{lem:ergodic} and~\ref{lem:limitnorms}). The argument has four ingredients. The second is new. The fourth follows from Austin's work \cite{Au13a}, but we give it a new proof, with an explicit constant.

\emph{Statistical sampling.} The sampling lemmas of \cite[\S3]{TZ10} hold for every prime $p$, including $p=2$. We need them with explicit error terms and for a different family of tests (\S\ref{sec:sampling}).

\emph{Corner witnesses.} The limit of a general correspondence need not be pairwise quasirandom. For a function $f$ on $W_n$ bounded by one and two directions $D_1\ne D_2$ there are functions $\alpha,\beta$ bounded by one, $\alpha$ invariant under $D_2$ and $\beta$ invariant under $D_1$, with $\E_{W_n}f\alpha\beta\ge\bnd f{D_1,D_2}^4$, the box norm along the two directions (Lemma~\ref{lem:cornerw}). We close the alphabet of the correspondence under the formation of these \emph{corner witnesses}. In the limit this gives $\tn F^4_{D_1,D_2}\le\|\E(F\mid Y_{D_1}\vee Y_{D_2})\|_{L^1(\mu)}$ for every measurable $F$ on $X$ bounded by one. Hence $Z_{D_1,D_2}(X)=Y_{D_1}\vee Y_{D_2}$ for each pair of directions, that is, $X$ satisfies (Z) (Lemma~\ref{lem:magic}).

\emph{The ergodic inverse theorem.} Theorem~\ref{thm:mainfull} provides an exact function $\Psi$ with $\int f_\infty\overline\Psi\,d\mu\ne0$. Approximating $\Psi$ by a function of finitely many coordinates and transferring the correlation back to $W_{n_j}$, we find that $f_j$ correlates, uniformly in $j$, with a function $\psi_j$ bounded by one with $\|\psi_j\|^8_\square$ close to $1$ (Proposition~\ref{prop:return}).

\emph{The $99\%$ inverse theorem.} By Theorem~\ref{thm:99}, $\psi_j$ is close in $L^1$ to a box phase, with which $f_j$ then correlates. This contradicts the choice of $f_j$. Theorem~\ref{thm:99} replaces the local testability of phase polynomials \cite[Lemma~4.5]{TZ10}. It is a special case of a stability theorem of Austin for partial difference equations over compact abelian groups \cite{Au13a}, combined with the fact that the exact solutions are the box phases (Proposition~\ref{prop:exact}). To make the paper self-contained, we give an alternative proof, which follows the proof of Proposition~\ref{prop:exact}. In that proof, the factors which depend on $x+y$ are twisted by a $2$-cocycle of $\F_p^n$. The description of these cocycles by alternating forms produces the bilinear form of the box phase. For approximate solutions the twist is a cocycle only up to an error which is small on average. A self-correction argument of Blum--Luby--Rubinfeld type \cite{BLR93} makes the error uniformly small, and then the twist is close to an exact cocycle (Lemma~\ref{lem:stab}).

We describe the correspondence in full where it differs from \cite{TZ10}, and refer to \cite{TZ10} for the parts which are the same.

\subsection{Quasirandom group actions}\label{ssec:introgeneral}
In \S\ref{sec:general} we extend the correspondence principle to frames of directions in $(\F_p^\omega)^k$. A family $(D_1,\dots,D_m)$ of subgroups of an abelian group is \emph{independent} if the sum $D_1+\dots+D_m$ is direct, that is, if $d_1+\dots+d_m=0$ with $d_j\in D_j$ implies $d_1=\dots=d_m=0$. For two subgroups this means that they intersect trivially. Thus any two of the directions $T$, $S$, $R$ are independent, but the family $(T,S,R)$ is not. For an independent family of subgroups of a finite abelian group, the inverse theorem for the box norm is elementary (Lemma~\ref{lem:indwitness}). If the alphabet is closed under the corresponding witnesses, then the limit systems are quasirandom for every independent family of sums of members of a given frame of directions. In other words, they satisfy hypothesis (Q) of \cite[Definition~7.6]{partI} (Theorem~\ref{thm:corrQ}). For example, for the directions of $k+1$ vectors of $\F_p^k$ in general position, that is, such that any $k$ of them form a basis of $\F_p^k$, it then follows from \cite[Corollary~7.9]{partI} that the box factor of the limit system is an abelian group extension of the join of the invariant factors (Corollary~\ref{cor:corrgp}). Section~\ref{sec:general} is not used in the proof of Theorem~\ref{thm:comb}. It provides the systems for the statement on general frames of directions in \cite[\S1.3]{partI}. It gives no new inverse theorem, since this would also require an ergodic inverse theorem with exact functions for these systems, and a $99\%$ inverse theorem (Remark~\ref{rem:corr}(2)).

\emph{Organisation.} In \S\ref{sec:ergodic} we fix notation and recall the results of \cite{partI} which we use. In \S\ref{ssec:boxW} we collect elementary facts on box norms on $W_n$, among them the corner witnesses. Section~\ref{sec:sampling} contains the sampling lemmas and the alphabet of the correspondence. In \S\ref{ssec:proofcomb} we prove Theorem~\ref{thm:comb}, assuming the $99\%$ inverse theorem, which we prove in \S\ref{ssec:99}. Section~\ref{sec:general} treats general frames of directions.

\subsection{AI Statement}
This project began in September 2026, when I learned from S.~Peluse that J. Leng had prompted the large language
model Astra and it had produced a finitary proof of an inverse theorem for the box norm associated
with the directions $(1,0)$, $(0,1)$ and $(1,-1)$ \cite{G55}. The problem is well known in the additive combinatorics community (e.g \cite{ Pe24b, Gr26}), and I had
highlighted it in my recent ICM talk \cite{Zi26}. In a forthcoming paper \cite{GLP}, Green, Leng and Peluse give an
interpretation of Astra's finitary proof. In this paper and in its companion \cite{partI}, I pursue
a dynamical approach.

The paper was written with the assistance of the language models Claude Opus 5.5 and Claude Fable 5.1, developed by Anthropic.
In my prompts I introduced the relevant background. I worked in collaborative mode on two separate projects, one on the combinatorial 
result via the correspondence principle and one on the ergodic theorem for three dependent directions. 
After a couple of weeks of exploring both projects, I was able to pin down what the finitary inverse theorem for the box norm 
along two directions translates to in the ergodic setting, namely the pairwise quasirandomness of the limit systems. 
In the remaining prompts I guided the model, step by step, through the proof of the combinatorial result; the proofs were written 
by Claude under my close supervision. Finally, running the language model Claude Fable~5.2 on this 
paper and its companion \cite{partI} led to simplifications of some of the arguments, and to the alignment of the notation and the 
numbering of the two papers. A further companion paper to this paper and to \cite{partI}, written essentially by Claude, proves the 
corresponding inverse theorem in the cyclic setting; it is available on the author's webpage.

\section{Notation and background}\label{sec:ergodic}
In this section we fix notation and recall the facts on box seminorms and on $2$-cocycles which we use. They are taken from \cite{partI}, except for Lemma~\ref{lem:iterated} and Corollary~\ref{cor:lipschitz}, which we prove.

\subsection{Notation}\label{ssec:notation}
We write $\N=\{1,2,\dots\}$, $S^1:=\{\zeta\in\C:|\zeta|=1\}$ and $\D:=\{\zeta\in\C:|\zeta|\le1\}$. A function is \emph{bounded by one} if it takes values in $\D$, and $\cj$ denotes complex conjugation. Let $e_1,e_2,\dots$ be the standard basis of $\Fo$, and for $m\ge0$ let $\F_p^m\subseteq\Fo$ be the span of $e_1,\dots,e_m$. The points of $W_n$ are written $z=(x,y)$. The groups $V_n$ and $W_n$ carry the uniform probability measures, $\|f\|_{L^q(W_n)}:=(\E_{z\in W_n}|f(z)|^q)^{1/q}$ and $\langle f_1,f_2\rangle:=\E f_1\overline{f_2}$. The operators $\Delta_w$ commute with each other, and $\Delta_w(ff')=\Delta_wf\cdot\Delta_wf'$. For a bilinear form $B$ we write $B^{\mathrm t}(h,g):=B(g,h)$ and $\Alt(B):=B-B^{\mathrm t}$. The form $B$ is \emph{symmetric} if $\Alt(B)=0$, and \emph{alternating} if $B(g,g)=0$ for all $g$. For $p=2$ alternating forms are symmetric, and $\Alt(B)$ is alternating for every $B$.

\subsection{Box seminorms}\label{ssec:seminorms}
We use the following facts on the box seminorms \eqref{eq:boxrec}, which are due to Host \cite{Ho09} and Tao and Ziegler \cite{TZ16}. We take them in the form of \cite[\S2.2]{partI}, where the box seminorms are defined by cubic measures and shown to satisfy \eqref{eq:boxrec} \cite[(2.2)]{partI}. Part~(a) below is \cite[(C1)]{partI}, (b) is \cite[(C2)]{partI}, (c) is \cite[(2.2)]{partI}, and (d) is \cite[(C3)]{partI}.

\begin{proposition}[Properties of box seminorms {\cite[\S2.2]{partI}}]\label{prop:TZ}
Let a countable abelian group $\Gamma$ act on $(X,\mu)$, not necessarily ergodically, and let $H_1,\dots,H_d\le\Gamma$.
\begin{enumerate}[(a)]
\item $\tn f_{H_1,\dots,H_d}$ is symmetric in $H_1,\dots,H_d$.
\item $\tn\cdot_{H_1,\dots,H_d}$ is a seminorm on $L^\infty(\mu)$, and $\tn f_{H_1,\dots,H_{d-1}}\le\tn f_{H_1,\dots,H_d}$.
\item The limit in \eqref{eq:boxrec} exists for every F{\o}lner sequence $(\Phi_n)$ of $H_d$ and every $f\in L^\infty(\mu)$, and it does not depend on the F{\o}lner sequence.
\item \textup{(Box factors.)} There is a factor $Z_{H_1,\dots,H_d}(X)$ of $X$ such that, for $f\in L^\infty(\mu)$, $\tn f_{H_1,\dots,H_d}=0$ if and only if $\E(f\mid Z_{H_1,\dots,H_d}(X))=0$. It is symmetric in $H_1,\dots,H_d$ and increasing in $d$, and $Z_{H_1}(X)=\cI(H_1)$. In particular, $\cI(H_i)\subseteq Z_{H_1,\dots,H_d}(X)$ for each $i$.
\end{enumerate}
\end{proposition}

The correspondence principle uses the box seminorms in the form of iterated limits of finite averages, with independent scales in the different directions.

\begin{lemma}[Box seminorms as iterated limits]\label{lem:iterated}
Let a countable abelian group $\Gamma$ act on $(X,\mu)$, let $F\in L^\infty(\mu)$, and let $D_1,\dots,D_k\le\Gamma$ be subgroups, each the union of an increasing sequence $(Q_{i,m})_{m\ge0}$ of finite subgroups. For $m_1,\dots,m_k\ge0$ put
\[I_F(m_1,\dots,m_k):=\E_{g_1\in Q_{1,m_1}}\cdots\E_{g_k\in Q_{k,m_k}}\int_X\Delta_{g_1}\cdots\Delta_{g_k}F\,d\mu .\]
Then the iterated limit $\lim_{m_1\to\infty}\lim_{m_2\to\infty}\cdots\lim_{m_k\to\infty}I_F(m_1,\dots,m_k)$ exists and equals $\tn F_{D_1,\dots,D_k}^{2^k}$. Here existence means that, for each $i$ and all fixed $m_1,\dots,m_{i-1}$, the limit as $m_i\to\infty$ of the $(k-i)$-fold iterated limit exists. In particular, for a $G$-system with $V=\Fo$ and directions $D_1,\dots,D_k$ we may take $Q_{i,m}:=\{(D_i)_g:g\in\F_p^m\}$. Then
\[I_F(m_1,\dots,m_k)=\E_{g_1\in\F_p^{m_1}}\cdots\E_{g_k\in\F_p^{m_k}}\int_X\Delta_{(D_1)_{g_1}}\cdots\Delta_{(D_k)_{g_k}}F\,d\mu .\]
\end{lemma}

\begin{proof}
We induct on $k$. For $h\in\Gamma$ let $U_hF:=F\circ h$, a unitary operator on $L^2(\mu)$. For a finite subgroup $K\le\Gamma$, $\E_{h\in K}U_h$ is the orthogonal projection onto the $K$-invariant functions. For $k=1$, the finite subgroups $Q_{1,m}$ increase and exhaust $D_1$. Hence the projections $\E_{g\in Q_{1,m}}U_g$ decrease and converge strongly to the orthogonal projection onto the $D_1$-invariant functions, which is $\E(\cdot\mid\cI(D_1))$. Thus $I_F(m)=\langle\E_{g\in Q_{1,m}}U_gF,F\rangle\to\langle\E(F\mid\cI(D_1)),F\rangle=\tn F_{D_1}^2$.

Let $k\ge2$. By definition, $I_F(m_1,\dots,m_k)=\E_{g_1\in Q_{1,m_1}}I'_{\Delta_{g_1}F}(m_2,\dots,m_k)$, where $I'$ is the corresponding quantity for $D_2,\dots,D_k$. For fixed $m_1$ this is a finite average, and by the induction hypothesis each term has an iterated limit, equal to $\tn{\Delta_{g_1}F}_{D_2,\dots,D_k}^{2^{k-1}}$. Hence the $(k-1)$-fold iterated limit of $I_F$ exists and equals $\E_{g_1\in Q_{1,m_1}}\tn{\Delta_{g_1}F}_{D_2,\dots,D_k}^{2^{k-1}}$. The increasing finite subgroups $Q_{1,m}$ exhaust $D_1$, so they form a F\o lner sequence of $D_1$. By~\eqref{eq:boxrec} and Proposition~\ref{prop:TZ}(c), the limit as $m_1\to\infty$ exists and equals $\tn F_{D_2,\dots,D_k,D_1}^{2^k}$. This is $\tn F_{D_1,\dots,D_k}^{2^k}$, by Proposition~\ref{prop:TZ}(a).
\end{proof}

\begin{corollary}[Lipschitz bound]\label{cor:lipschitz}
Let $\Gamma$, $X$ and $D_1,\dots,D_k$ be as in Lemma~\ref{lem:iterated}, and let $F,F'\in L^\infty(\mu)$ be bounded by one. Then
\[\bigl|\tn F_{D_1,\dots,D_k}^{2^k}-\tn{F'}_{D_1,\dots,D_k}^{2^k}\bigr|\le2^k\|F-F'\|_{L^1(\mu)} .\]
\end{corollary}

\begin{proof}
The integrand in $I_F(m_1,\dots,m_k)$ is a product of $2^k$ factors of the form $F\circ Q$ or $\overline F\circ Q$ with $Q$ measure preserving. Replacing $F$ by $F'$ one factor at a time changes $I_F$ by at most $2^k\|F-F'\|_{L^1(\mu)}$. The claim follows by Lemma~\ref{lem:iterated}.
\end{proof}

\subsection{Two-cocycles}\label{ssec:cocycles}
Let $V$ be a vector space over $\F_p$. A \emph{half} of an alternating bilinear form $\omega\colon V\times V\to\F_p$ is a bilinear form $N$ with $\Alt(N)=\omega$. Halves exist in every characteristic. Indeed, if $(e_i)_{i\in I}$ is a basis of $V$ indexed by a totally ordered set, then $N(e_i,e_j):=\omega(e_i,e_j)$ for $i<j$ and $N(e_i,e_j):=0$ for $i\ge j$ defines a half. For odd $p$ the alternating form $\frac12\omega$ is a half, where $\frac12$ denotes multiplication by $\frac{p+1}2$ on $\F_p$. Two halves differ by a symmetric form. Indeed, if $\Alt(N)=\Alt(N')=\omega$, then $\Alt(N-N')=\Alt(N)-\Alt(N')=0$.

\begin{lemma}[Two-cocycles with trivial coefficients {\cite[Lemma~16.2]{partI}}]\label{lem:alt}
Let $c\colon V\times V\to\T$ satisfy $c(g,g')+c(g+g',g'')=c(g,g'+g'')+c(g',g'')$ for all $g,g',g''\in V$. Then $\Alt(c)(g,g')=c(g,g')-c(g',g)$ is an alternating bilinear form with values in $\F_p$. For every half $N$ of $\Alt(c)$ there is $\vartheta\colon V\to\T$ with $c(g,g')=N(g,g')+\vartheta(g)+\vartheta(g')-\vartheta(g+g')$ for all $g,g'\in V$. For odd $p$ this holds in particular with $N=\frac12\Alt(c)$.
\end{lemma}

Here $\Alt(c)$ is an alternating bicharacter of $V$ by \cite[Lemma~16.2(a)]{partI}, and it takes values in $\F_p$ since $pg=0$. A symmetric bilinear form $Q\colon V\times V\to\F_p$ satisfies the hypothesis of Lemma~\ref{lem:alt}, with $\Alt(Q)=0$. Hence there is $\vartheta_Q\colon V\to\T$ with $\vartheta_Q(g)+\vartheta_Q(g')-\vartheta_Q(g+g')=Q(g,g')$. One can also check directly that the following functions work. For odd $p$, $\vartheta_Q(g):=-\frac12Q(g,g)$. For $p=2$, $\vartheta_Q(g):=-\frac14\tilde q(g)$, where $\tilde q\colon V\to\Z/4$ is a quadratic refinement of $2Q$, that is, $\tilde q(g+g')-\tilde q(g)-\tilde q(g')\equiv2Q(g,g')\pmod4$. In a basis $(e_i)$ one can take $\tilde q(\sum_ix_ie_i)=\sum_iQ(e_i,e_i)x_i+2\sum_{i<j}Q(e_i,e_j)x_ix_j$, with $x_i\in\{0,1\}$ and the values $Q(e_i,e_j)\in\F_2$ lifted to $\{0,1\}$.
\section{Box norms on \texorpdfstring{$\F_p^n\times\F_p^n$}{Fp\textasciicircum n x Fp\textasciicircum n}}\label{ssec:boxW}
In this section we collect elementary facts on box norms on $W_n$: the basic properties, the box phases, the bound of Proposition~\ref{prop:heis}, and the corner witnesses. For $g\in V_n$ put
\begin{equation}\label{eq:directions}
T_g:=(g,0),\qquad S_g:=(0,g),\qquad R_g:=(g,-g),
\end{equation}
and call the subgroups $T:=\{T_g:g\in V_n\}$, $S$ and $R$ of $W_n$ the three \emph{directions}. Translation by $T_g$, $S_h$ and $R_k$ is the action of the finite model. A function on $W_n$ is invariant under translation by $T$, by $S$ or by $R$ if and only if it is a function of $y$, of $x$ or of $x+y$, respectively.

\begin{definition}[Box norms along directions]\label{def:boxdir}
For directions $D_1,\dots,D_k\in\{T,S,R\}$ and $f\colon W_n\to\C$ put
\[\bnd f{D_1,\dots,D_k}^{2^k}:=\E_{z\in W_n}\,\E_{g_1,\dots,g_k\in V_n}\,\Delta_{(D_1)_{g_1}}\cdots\Delta_{(D_k)_{g_k}}f(z).\]
For a direction $D$ let $P_Df(z):=\E_{g\in V_n}f(z+D_g)$ be the average of $f$ over the coset $z+D$.
\end{definition}

Thus $\bnd f{T,S,R}=\|f\|_\square$ is the norm \eqref{eq:combnorm}.

\begin{lemma}[Basic properties]\label{lem:box-basic}
Let $D_1,\dots,D_k$ be directions and $f,f'\colon W_n\to\C$.
\begin{enumerate}[(a)]
\item $\bnd f{D_1,\dots,D_k}$ is the box seminorm $\tn f_{D_1,\dots,D_k}$ for the action of $W_n$ on itself by translations. In particular, it is symmetric in $D_1,\dots,D_k$, and $\bnd f{T,S,R}=\tn f_{T,S,R}$ for the finite model.
\item The number $\bnd f{D_1,\dots,D_k}^{2^k}$ is real and non-negative. Moreover, $|\E_{W_n}f|\le\bnd f{D_1}$, and $\bnd f{D_1,\dots,D_{k-1}}\le\bnd f{D_1,\dots,D_k}$ for $k\ge2$.
\item For $k\ge2$, $\bnd f{D_1,\dots,D_k}^{2^k}=\E_{g\in V_n}\bnd{\Delta_{(D_k)_g}f}{D_1,\dots,D_{k-1}}^{2^{k-1}}$.
\item If $f$ and $f'$ are bounded by one, then $\bigl|\bnd f{D_1,\dots,D_k}^{2^k}-\bnd{f'}{D_1,\dots,D_k}^{2^k}\bigr|\le2^k\|f-f'\|_{L^1(W_n)}$.
\item Let $D_1\ne D_2$. Then $\theta\colon V_n\times V_n\to W_n$, $\theta(u,w):=(D_1)_u+(D_2)_w$, is a group isomorphism, and with $\tilde f:=f\circ\theta$,
\[\bnd f{D_1,D_2}^4=\E_{u,u',w,w'\in V_n}\tilde f(u,w)\overline{\tilde f(u',w)}\,\overline{\tilde f(u,w')}\tilde f(u',w')=\E_{w,w'\in V_n}\Bigl|\E_{u\in V_n}\tilde f(u,w)\overline{\tilde f(u,w')}\Bigr|^2 .\]
\end{enumerate}
\end{lemma}

\begin{proof}
Since $P_{D_1}$ is the orthogonal projection onto the $D_1$-invariant functions, we have $\tn\psi^2_{D_1}=\langle P_{D_1}\psi,\psi\rangle=\E_{z\in W_n}\E_{g\in V_n}\Delta_{(D_1)_g}\psi(z)$ for $\psi\colon W_n\to\C$. Unwinding \eqref{eq:boxrec} with the constant F{\o}lner sequences given by the finite groups $D_i$, we obtain (a). Part (b) follows from (a), Proposition~\ref{prop:TZ}(b) and $\tn f_{D_1}=\|P_{D_1}f\|_{L^2(W_n)}\ge|\E_{W_n}P_{D_1}f|=|\E_{W_n}f|$. Part (c) follows from the definition by averaging first over $z$ and $g_1,\dots,g_{k-1}$. For (d), replace $f$ by $f'$ in the $2^k$ factors of $\Delta_{(D_1)_{g_1}}\cdots\Delta_{(D_k)_{g_k}}f(z)$ one at a time. Each factor is evaluated at a point which is uniformly distributed on $W_n$ when $(z,g_1,\dots,g_k)$ is, and $|\prod_ja_j-\prod_jb_j|\le\sum_j|a_j-b_j|$ for $a_j,b_j\in\D$.

It remains to prove (e). Translation by $(D_1)_g$, respectively $(D_2)_g$, corresponds under $\theta$ to $(u,w)\mapsto(u+g,w)$, respectively $(u,w)\mapsto(u,w+g)$. Therefore
\[\bnd f{D_1,D_2}^4=\E_{u,w,g,h\in V_n}\tilde f(u+g,w+h)\overline{\tilde f(u+g,w)}\,\overline{\tilde f(u,w+h)}\tilde f(u,w),\]
which is the first expression after the substitution $u'=u+g$, $w'=w+h$. Expanding the square gives the second.
\end{proof}

We now turn to the box phases.

\begin{lemma}[Symmetric phases]\label{lem:symfinite}
Let $Q\colon V_n\times V_n\to\F_p$ be a symmetric bilinear form and $\vartheta:=-\vartheta_Q$, with $\vartheta_Q$ as in \S\ref{ssec:cocycles}. Then $\e(Q(x,y))=\e(\vartheta(x+y))\,\e(-\vartheta(x))\,\e(-\vartheta(y))$ for all $x,y\in V_n$. Consequently, $\sP(W_n)$ does not change if the forms $B$ are restricted to a set of representatives of the bilinear forms modulo the symmetric ones.
\end{lemma}

\begin{proof}
The identity is $\vartheta_Q(x)+\vartheta_Q(y)-\vartheta_Q(x+y)=Q(x,y)$. The factors $\e(-\vartheta(x))$, $\e(-\vartheta(y))$ and $\e(\vartheta(x+y))$ have modulus one and can be absorbed into $a$, $b$ and $c$.
\end{proof}

For odd $p$, for instance, we may take the alternating forms $B$, and in every characteristic the forms which are strictly upper triangular in a fixed basis.

\begin{lemma}[Box phases]\label{lem:phases}
Let $f\colon W_n\to\C$ and $\phi\in\sP(W_n)$.
\begin{enumerate}[(a)]
\item $\Delta_{T_g}\Delta_{S_h}\Delta_{R_k}\phi\equiv1$ for all $g,h,k\in V_n$. In particular, $\bn\phi=1$.
\item $|\E_{W_n}f\overline\phi|\le\bn f$.
\end{enumerate}
\end{lemma}

\begin{proof}
Let $\phi(x,y)=a(x)b(y)c(x+y)\e(B(x,y))$. By bilinearity, $B(x+g,y)-B(x,y)=B(g,y)=B(g,x+y)-B(g,x)$. Hence
\[\Delta_{T_g}\phi(x,y)=\Bigl(a(x+g)\overline{a(x)}\e(-B(g,x))\Bigr)\cdot\Bigl(c(x+y+g)\overline{c(x+y)}\e(B(g,x+y))\Bigr)\]
is the product of a function of $x$ and a function of $x+y$, both of modulus one. The first factor is invariant under translation by $S$, so $\Delta_{S_h}$ maps it to $1$. Thus $\Delta_{S_h}\Delta_{T_g}\phi$ is a function of $x+y$ of modulus one, which is invariant under translation by $R$, and $\Delta_{R_k}$ maps it to $1$. As the $\Delta_w$ commute, this proves (a). Only the bilinearity of $B$ was used, so (a) holds in every characteristic.

For (b), Lemma~\ref{lem:box-basic}(b), applied three times, gives $|\E_{W_n}f\overline\phi|\le\bnd{f\overline\phi}{T}\le\bnd{f\overline\phi}{T,S}\le\bn{f\overline\phi}$. By the product rule and part~(a), $\Delta_{T_g}\Delta_{S_h}\Delta_{R_k}(f\overline\phi)=\Delta_{T_g}\Delta_{S_h}\Delta_{R_k}f$, so $\bn{f\overline\phi}=\bn f$.
\end{proof}

The bilinear term of a box phase cannot be omitted, by the following bound.

\begin{proposition}[Heisenberg bound]\label{prop:heis}
Let $B$ be a bilinear form on $V_n$ such that $\Alt(B)=B-B^{\mathrm t}$ has rank $2m$. Then
\begin{equation}\label{eq:heisbound}
\big|\E_{x,y\in V_n}\,\e(B(x,y))\,a(x)\,b(y)\,c(x+y)\big|\le p^{-m/2}
\end{equation}
for all $a,b,c\colon V_n\to\C$ bounded by one.
\end{proposition}

\begin{proof}
We first reduce to the case in which $\Alt(B)$ is non-degenerate. Then we write the average as an average over a group $\Heis_B$ of order $p^{2m+1}$, where the bound follows from the mixing argument of Gowers \cite[Lemma~3.2]{Go08}.

Let $V_0:=\rad\Alt(B)$, so that $B(k,\cdot)=B(\cdot,k)$ for $k\in V_0$, and let $V'$ be a complement of $V_0$ in $V_n$. Then $\Alt(B)|_{V'}$ is non-degenerate of rank $2m$. Writing $x=x'+k_x$ and $y=y'+k_y$ with $x',y'\in V'$ and $k_x,k_y\in V_0$, we have
\[B(x,y)=B(x',y')+Q(x,y),\qquad Q(x,y):=B(k_y,x')+B(k_x,y')+B(k_x,k_y),\]
and $Q$ is a symmetric bilinear form, since $B(k_x,k_y)=B(k_y,k_x)$. By Lemma~\ref{lem:symfinite}, $\e(Q)$ can be absorbed into $a$, $b$ and $c$, which remain bounded by one. Averaging over $(k_x,k_y)\in V_0^2$ with $(x',y')$ fixed, we see that the left side of \eqref{eq:heisbound} is at most the maximum over $k,k'\in V_0$ of $|\E_{x',y'\in V'}\e(B(x',y'))\tilde a(x'+k)\tilde b(y'+k')\tilde c(x'+y'+k+k')|$, where $\tilde a,\tilde b,\tilde c$ are bounded by one. For fixed $k,k'$ the functions $x'\mapsto\tilde a(x'+k)$, $y'\mapsto\tilde b(y'+k')$ and $t\mapsto\tilde c(t+k+k')$ are functions on $V'\cong\F_p^{2m}$ bounded by one. Hence it suffices to treat the case $n=2m$ with $\Alt(B)$ non-degenerate.

Let $\Heis_B:=V_n\times\F_p$ with the product $(x,s)\cdot(y,t):=(x+y,\,s+t+B(x,y))$. Since $B$ is bilinear, $\Heis_B$ is a group of order $p^{2m+1}$, with identity $(0,0)$ and $(x,s)^{-1}=(-x,-s+B(x,x))$, and its center contains $\mathsf Z_B:=\{0\}\times\F_p$. Put
\[a^\sharp(x,s):=a(x)\,\e(-s),\qquad b^\sharp(y,t):=b(y)\,\e(-t),\qquad c^\sharp(z,u):=c(z)\,\e(u).\]
For $g=(x,s)$ and $h=(y,t)$ we have $gh=(x+y,s+t+B(x,y))$, and therefore
\begin{equation}\label{eq:heislift}
\E_{g,h\in\Heis_B}a^\sharp(g)\,b^\sharp(h)\,c^\sharp(gh)=\E_{x,y\in V_n}a(x)\,b(y)\,c(x+y)\,\e(B(x,y)).
\end{equation}
The function $a^\sharp$ satisfies $a^\sharp((0,u)g)=\e(-u)a^\sharp(g)$.

Let $\rho$ be an irreducible unitary representation of $\Heis_B$ on which $\mathsf Z_B$ acts by a non-trivial character $\chi$. If $g=(x,s)$ with $x\ne0$, choose $y$ with $\Alt(B)(y,x)\ne0$ and put $h_y:=(y,0)$. Then $h_ygh_y^{-1}=(0,\Alt(B)(y,x))\,g$, so that $\tr\rho(g)=\chi(\Alt(B)(y,x))\tr\rho(g)$. Here $\chi(\Alt(B)(y,x))\ne1$, since a non-trivial character of $\F_p$ takes the value $1$ only at $0$. Thus $\tr\rho$ vanishes outside $\mathsf Z_B$. On $\mathsf Z_B$ we have $\rho(0,u)=\chi(u)\,\mathrm{Id}$, so $|\tr\rho|=\dim\rho$ there, and $\mathsf Z_B$ has $p$ of the $p^{2m+1}$ elements of $\Heis_B$. Since $\rho$ is irreducible, Schur orthogonality gives $1=\E_{g\in\Heis_B}|\tr\rho(g)|^2=p^{-2m}(\dim\rho)^2$, that is, $\dim\rho=p^m$.

Let $\Phi,\Phi'\colon\Heis_B\to\C$, and let $\rho$ be an irreducible unitary representation of $\Heis_B$. Let $\hat\Phi(\rho):=\E_{g\in\Heis_B}\Phi(g)\rho(g)$ and $(\Phi*\Phi')(g'):=\E_{g\in\Heis_B}\Phi(g)\Phi'(g^{-1}g')$. Then $\widehat{\Phi*\Phi'}(\rho)=\hat\Phi(\rho)\hat\Phi'(\rho)$, and by Plancherel's formula $\|\Phi\|^2_{L^2(\Heis_B)}=\sum_\rho\dim\rho\,\|\hat\Phi(\rho)\|^2_{\HS}$, where the sum is over the irreducible representations up to equivalence. Substituting $g\mapsto(0,u)g$ in the definition of $\widehat{a^\sharp}(\rho)$ shows that $\widehat{a^\sharp}(\rho)=0$ unless $\mathsf Z_B$ acts on $\rho$ by the non-trivial character $u\mapsto\e(u)$. Hence $\dim\rho=p^m$ whenever $\widehat{a^\sharp}(\rho)\ne0$, and then $\|\widehat{a^\sharp}(\rho)\|_{\mathrm{op}}^2\le\|\widehat{a^\sharp}(\rho)\|^2_{\HS}\le p^{-m}\|a^\sharp\|^2_{L^2(\Heis_B)}$. Therefore
\[\|a^\sharp*b^\sharp\|^2_{L^2(\Heis_B)}=\sum_\rho\dim\rho\,\|\widehat{a^\sharp}(\rho)\,\widehat{b^\sharp}(\rho)\|^2_{\HS}\le p^{-m}\|a^\sharp\|^2_{L^2(\Heis_B)}\|b^\sharp\|^2_{L^2(\Heis_B)}\le p^{-m}.\]
The left side of \eqref{eq:heislift} equals $\E_{g\in\Heis_B}(a^\sharp*b^\sharp)(g)\,c^\sharp(g)$, so its modulus is at most $\|a^\sharp*b^\sharp\|_{L^2(\Heis_B)}\|c^\sharp\|_{L^2(\Heis_B)}\le p^{-m/2}$.
\end{proof}

The bound \eqref{eq:heisbound} is attained for every $B$. Indeed, by Lemma~\ref{lem:symfinite} we may change $B$ by a symmetric form, and multiply $a$, $b$ and $c$ by functions of modulus one. In a symplectic basis of $\Alt(B)$ we may therefore assume that $B(x,y)=\sum_{j=1}^mx_{2j-1}y_{2j}$. For odd $p$ put $a(x):=\e\bigl(\frac12\sum_jx_{2j-1}^2\bigr)$, $b(y):=\e\bigl(\frac12\sum_jy_{2j}^2\bigr)$ and $c:=1$. Then $B(x,y)+\frac12\sum_jx_{2j-1}^2+\frac12\sum_jy_{2j}^2=\frac12\sum_j(x_{2j-1}+y_{2j})^2$, so the average in \eqref{eq:heisbound} is a product of $m$ normalized Gauss sums, each of modulus $p^{-1/2}$. For $p=2$ put $a(x):=i^{x_1+x_3+\dots+x_{2m-1}}$, $b(y):=i^{y_2+y_4+\dots+y_{2m}}$ and $c:=1$, with the coordinates lifted to $\{0,1\}$. Then each of the $m$ blocks contributes the factor $\frac14(1+i+i+1)=\frac{1+i}2$, of modulus $2^{-1/2}$.

The last lemma of this section is the elementary inverse theorem for two directions \cite[\S1.1]{partI}. We record an explicit choice of the correlating product, which we use to define the alphabet of the correspondence in \S\ref{ssec:alphabet}. \emph{For every $n$ we fix, once and for all, a total order on $W_n$}, for instance the lexicographic order with respect to the standard basis and the order $0<1<\dots<p-1$ on $\F_p$.

\begin{lemma}[Corner witnesses]\label{lem:cornerw}
Let $D_1\ne D_2$ be directions and $f\colon W_n\to\D$. There are $\alpha,\beta\colon W_n\to\D$ such that $\alpha$ is invariant under translation by $D_2$, $\beta$ is invariant under translation by $D_1$, and
\[\E_{z\in W_n}f(z)\,\alpha(z)\,\beta(z)\ \ge\ \bnd f{D_1,D_2}^4 .\]
In particular, the left side is real. We call the pair $(\alpha,\beta)$ defined by~\eqref{eq:witnesses} below, in terms of the fixed total order on $W_n$, the \emph{corner witnesses} of $f$ for $(D_1,D_2)$.
\end{lemma}

\begin{proof}
Let $\theta$ and $\tilde f:=f\circ\theta$ be as in Lemma~\ref{lem:box-basic}(e). For $(u_0,w_0)\in V_n\times V_n$ put
\[I(u_0,w_0):=\E_{u,w\in V_n}\tilde f(u,w)\overline{\tilde f(u_0,w)}\,\overline{\tilde f(u,w_0)}\tilde f(u_0,w_0).\]
By Lemma~\ref{lem:box-basic}(e), $\E_{u_0,w_0}I(u_0,w_0)=\bnd f{D_1,D_2}^4\ge0$, so $\max|I|\ge\bnd f{D_1,D_2}^4$. Let $(u_0,w_0)$ be the first point, in the order on $W_n$ transported by $\theta$, at which $|I|$ is maximal. Let $\omega:=\overline{I(u_0,w_0)}/|I(u_0,w_0)|$ if $I(u_0,w_0)\ne0$ and $\omega:=1$ otherwise, so that $\omega I(u_0,w_0)=|I(u_0,w_0)|$, and define
\begin{equation}\label{eq:witnesses}
\alpha(\theta(u,w)):=\omega\,\overline{\tilde f(u,w_0)}\,\tilde f(u_0,w_0),\qquad\beta(\theta(u,w)):=\overline{\tilde f(u_0,w)} .
\end{equation}
Then $\E_{W_n}f\alpha\beta=\omega I(u_0,w_0)=|I(u_0,w_0)|\ge\bnd f{D_1,D_2}^4$. The function $\alpha$ depends only on $u$, and translation by $D_2$ changes only $w$. Hence $\alpha$ is invariant under translation by $D_2$. Likewise, $\beta$ depends only on $w$ and is invariant under translation by $D_1$.
\end{proof}
\section{Statistical sampling}\label{sec:sampling}
In this section we record the sampling lemmas of the correspondence principle, and we define the alphabet of the correspondence and the accurate sampling sequences. The sampling lemmas of \cite[\S3]{TZ10} hold for every finite field of prime order, including $\F_2$, but they are stated with error terms $o(1)$. Moreover, the existence of accurate sampling sequences \cite[Proposition~3.13]{TZ10} is proved for the statistics of \cite[Definition~3.6]{TZ10}. We need explicit error terms (cf.\ \cite[Remark~3.2]{TZ10}) for the tests of Definition~\ref{def:tests} below. The arguments are those of \cite[Lemma~3.1, Corollary~3.3 and Proposition~3.13]{TZ10}, a second moment estimate and a union bound, and we give them briefly in order to record the constants.

We use random sampling along subspaces of $V_n$, as in \cite[\S3]{TZ10}. For a sequence $\bv=(v_i)_{i\ge1}$ in $V_n$ and $a=(a_i)\in\Fo$ put $a\cdot\bv:=\sum_ia_iv_i\in V_n$, and for $a=(a^{(1)},\dots,a^{(d)})\in(\Fo)^d$ put $a\cdot\bv:=(a^{(1)}\cdot\bv,\dots,a^{(d)}\cdot\bv)\in V_n^d$. For $g\in G=(\Fo)^2$ we write $\iota_\bv(g):=g\cdot\bv\in V_n^2=W_n$. Then $\iota_\bv\colon G\to W_n$ is a homomorphism, and
\begin{equation}\label{eq:iota}
\iota_\bv(T_a)=T_{a\cdot\bv},\qquad\iota_\bv(S_a)=S_{a\cdot\bv},\qquad\iota_\bv(R_a)=R_{a\cdot\bv}\qquad(a\in\Fo).
\end{equation}
The space $V_n^\N$ of sequences carries the product of the uniform probability measures, so that the $v_i$ are independent and uniformly distributed.

\subsection{Random sampling}\label{ssec:randomsampling}

\begin{lemma}[Sampling with a fixed initial segment; cf.~{\cite[Lemma~3.1 and Corollary~3.3]{TZ10}}]\label{lem:sampling}
Let $d\ge1$, let $0\le m_0<m$ be integers, and let $\psi\colon V_n^{m_0}\times V_n^d\to\D$ be any function. If $v_1,\dots,v_m\in V_n$ are independent and uniformly distributed, then
\[\E\,\Bigl|\E_{a\in(\F_p^m)^d}\psi(v_1,\dots,v_{m_0};a\cdot\bv)-\E_{w\in V_n^d}\psi(v_1,\dots,v_{m_0};w)\Bigr|^2\le5\,p^{2d-(m-m_0)} .\]
\end{lemma}

\begin{proof}
We use the second moment method, conditionally on $v_1,\dots,v_{m_0}$. We first recall two facts from linear algebra. Let $M\ge1$, let $\mathbf u=(u_1,\dots,u_M)$ be uniformly distributed on $V_n^M$, and for $b\in\F_p^M$ put $b\cdot\mathbf u:=\sum_lb_lu_l$. If $b_1,\dots,b_k\in\F_p^M$ are linearly independent, then $(b_1\cdot\mathbf u,\dots,b_k\cdot\mathbf u)$ is uniformly distributed on $V_n^k$, being the image of $\mathbf u$ under a surjective homomorphism $V_n^M\to V_n^k$. Moreover, $k$ independent uniformly distributed elements of $\F_p^M$ are linearly dependent with probability at most $\sum_{j=1}^kp^{j-1-M}\le2p^{k-1-M}$.

Now condition on $v_1,\dots,v_{m_0}$, put $M:=m-m_0$ and $\mathbf u:=(v_{m_0+1},\dots,v_m)$, and write $a\in(\F_p^m)^d$ as $a=a_0+a_1$, where $a_0$ is supported on the first $m_0$ coordinates and $a_1$, regarded as an element of $(\F_p^M)^d$, on the last $M$. Thus $a\cdot\bv=a_0\cdot\bv+a_1\cdot\mathbf u$. Fix $a_0$, put $\varphi(w):=\psi(v_1,\dots,v_{m_0};a_0\cdot\bv+w)$ and $\mu:=\E_{w\in V_n^d}\varphi(w)=\E_{w\in V_n^d}\psi(v_1,\dots,v_{m_0};w)$, and let $Y:=\E_{a_1\in(\F_p^M)^d}\varphi(a_1\cdot\mathbf u)$. The facts just recalled, applied to the $d$ components of $a_1$, give $|\E_{\mathbf u}Y-\mu|\le2\cdot2p^{d-1-M}$. Applied to the $2d$ components of a pair $(a_1,a_1')$, they give $\E_{\mathbf u}|Y|^2\le|\mu|^2+2p^{2d-1-M}$. Hence
\[\E_{\mathbf u}|Y-\mu|^2=\bigl(\E|Y|^2-|\mu|^2\bigr)-2\operatorname{Re}\bigl(\overline\mu(\E Y-\mu)\bigr)\le2p^{2d-1-M}+8p^{d-1-M}\le10\,p^{2d-1-M}\le5\,p^{2d-M},\]
the last step because $p\ge2$.

Finally, the average over $a\in(\F_p^m)^d$ is the average over $a_0$ of the corresponding quantities $Y=Y_{a_0}$. By convexity, $|\E_{a_0}Y_{a_0}-\mu|^2\le\E_{a_0}|Y_{a_0}-\mu|^2$. Averaging over $a_0$ and over $v_1,\dots,v_{m_0}$, we obtain the claim.
\end{proof}

\begin{definition}[Tests]\label{def:test}
A \emph{test} consists of an integer $d\ge1$, integers $0\le m_0<m$, and a rule $\Psi$ that assigns to every $n\ge1$, every $f\colon W_n\to\D$ and every $(v_1,\dots,v_{m_0})\in V_n^{m_0}$ a function $\Psi_{f;v_1,\dots,v_{m_0}}\colon W_n\times V_n^d\to\D$. For $\bv\in V_n^\N$ we write $\Psi_{f;\bv}:=\Psi_{f;v_1,\dots,v_{m_0}}$. For $\theta>0$, the sequence $\bv$ \emph{passes} the test for $f$ with tolerance $\theta$ if
\[\E_{z\in W_n}\Bigl|\E_{a\in(\F_p^m)^d}\Psi_{f;\bv}(z;a\cdot\bv)-\E_{w\in V_n^d}\Psi_{f;\bv}(z;w)\Bigr|^2\le\theta .\]
\end{definition}

\begin{lemma}[A random sequence passes a given test]\label{lem:onetest}
Let a test, $n\ge1$, $f\colon W_n\to\D$ and $\theta>0$ be given. If $\bv\in V_n^\N$ is random, then the probability that $\bv$ does not pass the test for $f$ with tolerance $\theta$ is at most $5p^{2d-(m-m_0)}/\theta$.
\end{lemma}

\begin{proof}
For each $z\in W_n$ apply Lemma~\ref{lem:sampling} to $\psi(v_1,\dots,v_{m_0};w):=\Psi_{f;v_1,\dots,v_{m_0}}(z;w)$, average over $z$, and use Markov's inequality.
\end{proof}

\begin{proposition}[Universal scales; cf.~{\cite[Proposition~3.13]{TZ10}}]\label{prop:scales}
Let $s_0:=0$ and $s_r:=s_{r-1}+\lceil\log_p(200\,p^4r^5\,2^r)\rceil$ for $r\ge1$. For each $r\ge1$ let $\sT_r$ be a set of at most $20r^3$ tests, each with $d\le2$, $m=s_r$ and $m_0\le s_{r-1}$. Then for every $n\ge1$ and every $f\colon W_n\to\D$ there is $\bv\in V_n^\N$ which, for every $r\ge1$, passes every test in $\sT_r$ for $f$ with tolerance $r^{-2}$.
\end{proposition}

\begin{proof}
Let $\bv$ be random. By Lemma~\ref{lem:onetest}, with $d\le2$ and $m-m_0\ge s_r-s_{r-1}$, a test in $\sT_r$ fails with probability at most $5p^4r^2p^{-(s_r-s_{r-1})}\le(40r^32^r)^{-1}$. By the union bound over the at most $20r^3$ tests in $\sT_r$, some test in $\sT_r$ fails with probability at most $20r^3\cdot(40r^32^r)^{-1}=2^{-r-1}$. Thus some test in $\bigcup_{r\ge1}\sT_r$ fails with probability at most $\sum_{r\ge1}2^{-r-1}=\frac12<1$, and some $\bv$ passes every test.
\end{proof}

The scales $s_r$ depend only on $p$. In particular, they are the same for all $n$ and $f$. In \S\S\ref{sec:sampling} and~\ref{ssec:proofcomb}, $(s_r)_{r\ge0}$ denotes these scales. In \S\ref{sec:general} the scales are chosen differently.

\subsection{The alphabet}\label{ssec:alphabet}
The alphabet of \cite[\S4]{TZ10} consists of one letter for the given function and of the polynomial expressions in its translates. Our alphabet is, in addition, closed under the formation of corner witnesses. Every expression $E$ gives rise, for each pair $\pi$ of directions in
\[\Pi:=\{(T,S),\,(S,R),\,(R,T)\},\]
to two new letters, which are interpreted as the corner witnesses of the interpretation of $E$ for the pair $\pi$.

\begin{definition}[Letters, expressions and depth]\label{def:alphabet}
For a set $\sL'$ of symbols, an \emph{expression} over $\sL'$ is a tuple $E=(P;(\ell_1,g_1),\dots,(\ell_k,g_k))$ with $k\ge1$, $\ell_i\in\sL'$, $g_i\in G$, and $P$ a polynomial in $2k$ variables with coefficients in $\mathbb Q(i)$. Let $\sff$ be a symbol (the name of the given function), let $\sL_0:=\{\sff\}$, and for $j\ge0$ let $\sL_{j+1}$ be the union of $\sL_j$ and the set of all triples $\ell^{\pi,i}_E:=(\pi,i,E)$ with $\pi\in\Pi$, $i\in\{1,2\}$ and $E$ an expression over $\sL_j$. The symbol $\sff$ is chosen so that it is not a triple of this form. An expression over $\sL_j$ is also an expression over $\sL_{j+1}$. Hence the sets $\sL_j$ increase, and each expression $E$ over $\bigcup_j\sL_j$ gives rise to exactly two letters $\ell^{\pi,1}_E$, $\ell^{\pi,2}_E$ for each $\pi\in\Pi$. Put $\sL:=\bigcup_j\sL_j$, the set of \emph{letters}, and let $\sE$ be the set of expressions over $\sL$. Each of them is an expression over some $\sL_j$. Both sets are countable, and we fix an enumeration $\sE=\{E_1,E_2,\dots\}$. For $g=(a,b)\in G$ let $m(g)$ be the least $m\ge0$ with $a,b\in\F_p^m$. The \emph{depth} is defined recursively by $\dep(\sff):=0$, $\dep(E):=\max_i\max\{\dep(\ell_i),m(g_i)\}$ and $\dep(\ell^{\pi,1}_E)=\dep(\ell^{\pi,2}_E):=\dep(E)$.
\end{definition}

The letters and expressions are interpreted in $W_n$ as follows. Let $\rr\colon\C\to\D$, $\rr(\zeta):=\zeta/\max\{1,|\zeta|\}$, be the $1$-Lipschitz retraction onto $\D$. Corner witnesses are defined in terms of the total order on $W_n$ fixed in \S\ref{ssec:boxW}.

\begin{definition}[Interpretation]\label{def:interpretation}
Let $n\ge1$, $f\colon W_n\to\D$ and $\bv\in V_n^\N$. We define functions $\ell_{f,\bv}\colon W_n\to\D$ for $\ell\in\sL$ and $E_{f,\bv}\colon W_n\to\D$ for $E\in\sE$ by recursion on $j$. First, $\sff_{f,\bv}:=f$. If $E=(P;(\ell_i,g_i)_{i\le k})$ is an expression over $\sL_j$, then
\begin{equation}\label{eq:interpretation}
E_{f,\bv}(z):=\rr\Bigl(P\bigl(u_1,\dots,u_k,\overline{u_1},\dots,\overline{u_k}\bigr)\Bigr),\qquad u_i:=(\ell_i)_{f,\bv}\bigl(z+\iota_\bv(g_i)\bigr),
\end{equation}
and for $\pi=(D_1,D_2)\in\Pi$ the functions $(\ell^{\pi,1}_E)_{f,\bv}$ and $(\ell^{\pi,2}_E)_{f,\bv}$ are the corner witnesses $\alpha$ and $\beta$ of $E_{f,\bv}$ for $(D_1,D_2)$ (Lemma~\ref{lem:cornerw}).
\end{definition}

\begin{lemma}[Basic properties of the interpretation]\label{lem:interpretation}
Let $n\ge1$, $f\colon W_n\to\D$ and $\bv\in V_n^\N$.
\begin{enumerate}[(a)]
\item For $\ell\in\sL$ the function $\ell_{f,\bv}$ depends on $\bv$ only through $v_1,\dots,v_{\dep(\ell)}$, and for $E\in\sE$ the function $E_{f,\bv}$ depends on $\bv$ only through $v_1,\dots,v_{\dep(E)}$.
\item For $\pi=(D_1,D_2)\in\Pi$ and $E\in\sE$, the function $(\ell^{\pi,1}_E)_{f,\bv}$ is invariant under translation by $D_2$, the function $(\ell^{\pi,2}_E)_{f,\bv}$ is invariant under translation by $D_1$, and
\[\E_{z\in W_n}E_{f,\bv}(z)\,(\ell^{\pi,1}_E)_{f,\bv}(z)\,(\ell^{\pi,2}_E)_{f,\bv}(z)\ge\bnd{E_{f,\bv}}{D_1,D_2}^4 .\]
\end{enumerate}
\end{lemma}

\begin{proof}
Part (a) follows by induction on $j$, since $\iota_\bv(g)$ depends only on $v_1,\dots,v_{m(g)}$ and the corner witnesses of $E_{f,\bv}$ are determined by $E_{f,\bv}$. Part (b) is Lemma~\ref{lem:cornerw}.
\end{proof}

\subsection{Accurate sampling sequences}\label{ssec:accurate}
For $r\ge1$ let
\[\sE_r:=\{E_i:\ 1\le i\le r,\ \dep(E_i)\le s_{r-1}\}.\]
Then $\sE_r\subseteq\sE_{r+1}$ and $|\sE_r|\le r$. Since $s_r\to\infty$, for every $E\in\sE$ there is $r(E)\ge1$ such that $E\in\sE_r$ for all $r\ge r(E)$. The \emph{frames} are the elements of $\cD:=\{(T,S),(S,R),(R,T),(T,S,R)\}$. For a frame $\mathbf D=(D_1,\dots,D_k)$, integers $1\le r_1<\dots<r_k$, a function $\varphi\colon W_n\to\D$ and $\bv\in V_n^\N$, the \emph{sampled box average} is
\begin{equation}\label{eq:sampledbox}
A^{\mathbf D}_{r_1,\dots,r_k}(\varphi;\bv):=\E_{a_1\in\F_p^{s_{r_1}}}\cdots\E_{a_k\in\F_p^{s_{r_k}}}\E_{z\in W_n}\Delta_{(D_1)_{a_1\cdot\bv}}\cdots\Delta_{(D_k)_{a_k\cdot\bv}}\varphi(z).
\end{equation}

The tests (T1) and (T2) of the next definition are designed so that, for a sequence which passes them, the global averages and the box norms of the functions $E_{f,\bv}$ are approximated by their sampled counterparts (Lemma~\ref{lem:consequences}).

\begin{definition}[The tests $\sT_r$]\label{def:tests}
For $r\ge1$, the set $\sT_r$ consists of the following tests (Definition~\ref{def:test}).
\begin{enumerate}[label=(T\arabic*),leftmargin=3em]
\item For each $E\in\sE_r$: $d=2$, $m_0=s_{r-1}$, $m=s_r$ and $\Psi_{f;\bv}(z;w):=E_{f,\bv}(z+w)$ for $w\in V_n^2=W_n$.
\item For each frame $(D_1,\dots,D_k)\in\cD$, each $j\in\{1,\dots,k\}$, all integers $1\le r_1<\dots<r_j$ with $r_j=r$, and each $E\in\sE_{r_1}$: $d=1$, $m_0=s_{r_{j-1}}$ with $r_0:=r_1-1$, $m=s_r$, and
\begin{multline*}
\Psi_{f;\bv}(z;g):=\E_{a_1\in\F_p^{s_{r_1}}}\cdots\E_{a_{j-1}\in\F_p^{s_{r_{j-1}}}}\ \E_{g_{j+1},\dots,g_k\in V_n}\\
\Bigl[\Delta_{(D_1)_{a_1\cdot\bv}}\cdots\Delta_{(D_{j-1})_{a_{j-1}\cdot\bv}}\,\Delta_{(D_j)_g}\,\Delta_{(D_{j+1})_{g_{j+1}}}\cdots\Delta_{(D_k)_{g_k}}E_{f,\bv}\Bigr](z).
\end{multline*}
\end{enumerate}
\end{definition}

\begin{definition}[Accurate sequences]\label{def:accurate}
Let $n\ge1$ and $f\colon W_n\to\D$. A sequence $\bv\in V_n^\N$ is \emph{accurate} for $f$ if, for every $r\ge1$, it passes every test in $\sT_r$ for $f$ with tolerance $r^{-2}$ (cf.~\cite[Definition~3.6]{TZ10}).
\end{definition}

\begin{lemma}[Existence of accurate sequences]\label{lem:accurate}
\textup{(i)} Each element of $\sT_r$ is a test with $d\le2$, $m=s_r$ and $m_0\le s_{r-1}$. \textup{(ii)} $|\sT_r|\le13r^3\le20r^3$. Consequently, for every $n\ge1$ and every $f\colon W_n\to\D$ there is $\bv\in V_n^\N$ which is accurate for $f$.
\end{lemma}

\begin{proof}
For (i) we must check that $\Psi_{f;\bv}$ depends on $\bv$ only through $v_1,\dots,v_{m_0}$. In (T1) this follows from Lemma~\ref{lem:interpretation}(a), since $\dep(E)\le s_{r-1}$. In (T2), $\dep(E)\le s_{r_1-1}=s_{r_0}\le s_{r_{j-1}}$, and $a_i\cdot\bv$ with $a_i\in\F_p^{s_{r_i}}$, $i<j$, involves only $v_1,\dots,v_{s_{r_{j-1}}}$. Finally $m_0\le s_{r-1}$, because $r_{j-1}\le r-1$. For (ii), there are at most $r$ tests of type (T1). For (T2) there are $4$ frames, at most $3$ values of $j$, at most $r^{j-1}\le r^2$ choices of $r_1<\dots<r_{j-1}<r$, and at most $r$ choices of $E\in\sE_{r_1}$. Hence there are at most $12r^3$ tests of type (T2), and $|\sT_r|\le r+12r^3\le13r^3$. The last assertion follows from Proposition~\ref{prop:scales}, which allows, generously, $20r^3$ tests at level $r$.
\end{proof}

Part (A1) of the next lemma is the analogue of \cite[Lemma~3.11]{TZ10}, and part (A2) that of \cite[Lemma~3.9]{TZ10}.

\begin{lemma}[Consequences of accuracy]\label{lem:consequences}
Let $\bv$ be accurate for $f\colon W_n\to\D$, let $E\in\sE$, $\varphi:=E_{f,\bv}$ and $r\ge r(E)$. Then:
\begin{enumerate}[label=\textup{(A\arabic*)}]
\item $\E_{z\in W_n}\bigl|\E_{g\in\F_p^{s_r}\oplus\F_p^{s_r}}\varphi(z+\iota_\bv(g))-\E_{W_n}\varphi\bigr|\le1/r$;
\item $\bigl|A^{\mathbf D}_{r_1,\dots,r_k}(\varphi;\bv)-\bnd\varphi{D_1,\dots,D_k}^{2^k}\bigr|\le k/r_1$ for every frame $\mathbf D=(D_1,\dots,D_k)$ and all $r(E)\le r_1<\dots<r_k$.
\end{enumerate}
\end{lemma}

\begin{proof}
(A1) follows from the test (T1) for $E\in\sE_r$ and the Cauchy--Schwarz inequality, since $a\cdot\bv=\iota_\bv(a)$ for $a\in(\F_p^{s_r})^2\subseteq G$ and $\E_{w\in W_n}\varphi(z+w)=\E_{W_n}\varphi$. For (A2) we replace the sampled averages by the full averages one direction at a time. Let $A^{(i)}$ ($0\le i\le k$) be the average obtained from~\eqref{eq:sampledbox} by keeping the sampled averages over $a_1,\dots,a_i$ and replacing, for $l>i$, the average over $a_l\in\F_p^{s_{r_l}}$ of $\Delta_{(D_l)_{a_l\cdot\bv}}$ by the average over $g_l\in V_n$ of $\Delta_{(D_l)_{g_l}}$. Then $A^{(k)}=A^{\mathbf D}_{r_1,\dots,r_k}(\varphi;\bv)$ and $A^{(0)}=\bnd\varphi{D_1,\dots,D_k}^{2^k}$. If $\Psi$ is the function of the test (T2) for $\mathbf D$, $j=i$, $(r_1,\dots,r_i)$ and $E$, which belongs to $\sT_{r_i}$ because $E\in\sE_{r_1}$, then
\[A^{(i)}-A^{(i-1)}=\E_{z\in W_n}\Bigl[\E_{a\in\F_p^{s_{r_i}}}\Psi_{f;\bv}(z;a\cdot\bv)-\E_{g\in V_n}\Psi_{f;\bv}(z;g)\Bigr],\]
and $|A^{(i)}-A^{(i-1)}|\le1/r_i\le1/r_1$ by the Cauchy--Schwarz inequality. Summing over $i$, we obtain (A2).
\end{proof}

\section{Proof of the main theorem}\label{ssec:proofcomb}
We now prove Theorem~\ref{thm:comb}, assuming the $99\%$ inverse theorem (Theorem~\ref{thm:99}), which we prove in \S\ref{ssec:99}. Following \cite[\S4]{TZ10}, we encode a sequence of functions $f_j$ on $W_{n_j}$, sampled along accurate sequences, as $G$-invariant measures on a universal space, and we pass to a vague limit (\S\S\ref{ssec:universal}--\ref{ssec:limit}). The limit is a $G$-system $X$ with a function $f_\infty$. It is ergodic (Lemma~\ref{lem:ergodic}). The box seminorms of $f_\infty$, and more generally of the limits $\Xi_E$ of the sampled functions, along the frames of \S\ref{ssec:accurate} are the limits of the corresponding box norms on $W_{n_j}$ (Lemma~\ref{lem:limitnorms}). Moreover, $X$ is pairwise quasirandom (Lemma~\ref{lem:magic}). Theorem~\ref{thm:mainfull} applies to $X$, and transferring its conclusion back to the $f_j$ and applying Theorem~\ref{thm:99} gives a contradiction (\S\ref{ssec:conclusion}).

\subsection{The universal space}\label{ssec:universal}

\begin{definition}[Universal space; cf.~{\cite[Definition~4.1]{TZ10}}]\label{def:universal}
Let $\bOm:=(\D^{\sL})^G$ with the product topology. Its points are arrays $\zeta=(\zeta(g)_\ell)_{g\in G,\ell\in\sL}$. As $\sL$ and $G$ are countable, $\bOm$ is a compact metrisable space. The group $G$ acts on $\bOm$ by the homeomorphisms $(\tau_h\zeta)(g):=\zeta(g+h)$. For $\ell\in\sL$ let $\xi_\ell(\zeta):=\zeta(0)_\ell$, and for $E=(P;(\ell_i,g_i)_{i\le k})\in\sE$ let
\[\Xi_E(\zeta):=\rr\Bigl(P\bigl((\xi_{\ell_i}(\tau_{g_i}\zeta))_{i\le k},(\overline{\xi_{\ell_i}(\tau_{g_i}\zeta)})_{i\le k}\bigr)\Bigr),\]
a continuous function $\bOm\to\D$. For $n\ge1$, $f\colon W_n\to\D$, $\bv\in V_n^\N$ and $z\in W_n$ let $\zeta_z\in\bOm$ be given by $\zeta_z(g)_\ell:=\ell_{f,\bv}(z+\iota_\bv(g))$, and let $\mu_{f,\bv}:=\E_{z\in W_n}\delta_{\zeta_z}$.
\end{definition}

Since $\iota_\bv$ is a homomorphism, $\tau_h\zeta_z=\zeta_{z+\iota_\bv(h)}$ for $h\in G$. As $z\mapsto z+\iota_\bv(h)$ is a bijection of $W_n$, the measure $\mu_{f,\bv}$ is $G$-invariant. Comparing~\eqref{eq:interpretation} with the definition of $\Xi_E$ we obtain the \emph{correspondence identities}
\begin{equation}\label{eq:corr}
\xi_\ell(\tau_h\zeta_z)=\ell_{f,\bv}\bigl(z+\iota_\bv(h)\bigr),\qquad\Xi_E(\tau_h\zeta_z)=E_{f,\bv}\bigl(z+\iota_\bv(h)\bigr)\qquad(h\in G,\ z\in W_n).
\end{equation}

\begin{lemma}[The functions $\Xi_E$ are dense; cf.~{\cite[Lemma~4.2]{TZ10}}]\label{lem:density}
Let $\mu$ be a Borel probability measure on $\bOm$, let $F\colon\bOm\to\D$ be measurable and $\theta>0$. Then there is $E\in\sE$ with $\|F-\Xi_E\|_{L^1(\mu)}\le\theta$.
\end{lemma}

\begin{proof}
As in \cite[Lemma~4.2]{TZ10}. Continuous functions are dense in $L^1(\mu)$, and by the Stone--Weierstrass theorem the polynomials with coefficients in $\mathbb Q(i)$ in finitely many coordinates $\zeta(g)_\ell=\xi_\ell(\tau_g\zeta)$ and their conjugates are uniformly dense in the continuous functions on $\bOm$. Hence there is such a polynomial $P\bigl((\xi_{\ell_i}(\tau_{g_i}\zeta))_{i\le k},(\overline{\xi_{\ell_i}(\tau_{g_i}\zeta)})_{i\le k}\bigr)$ within $\theta$ of $F$ in $L^1(\mu)$. Since $\rr$ is $1$-Lipschitz and fixes the values of $F$, composing with $\rr$ does not increase the distance to $F$, and the composition is $\Xi_E$ for $E:=(P;(\ell_i,g_i)_{i\le k})$.
\end{proof}

\subsection{The limit system}\label{ssec:limit}

\begin{construction}[The limit system]\label{con:limit}
For $j\ge1$ let $n_j\ge1$ and $f_j\colon W_{n_j}\to\D$. For each $j$ let $\bv^{(j)}$ be accurate for $f_j$ (Lemma~\ref{lem:accurate}), let $\mu_j:=\mu_{f_j,\bv^{(j)}}$, and write $E^{(j)}:=E_{f_j,\bv^{(j)}}$ and $\ell^{(j)}:=\ell_{f_j,\bv^{(j)}}$ for $E\in\sE$, $\ell\in\sL$. As the Borel probability measures on $\bOm$ form a sequentially compact space for the vague topology, there are an infinite set $J\subseteq\N$ and a Borel probability measure $\mu$ on $\bOm$ such that $\int u\,d\mu_j\to\int u\,d\mu$ as $j\to\infty$ in $J$, for every continuous $u\colon\bOm\to\C$. Since each $\mu_j$ is $G$-invariant and $u\circ\tau_h$ is continuous whenever $u$ is, the measure $\mu$ is $G$-invariant. Let $X:=(\bOm,\mu)$, with the $G$-action $T_g:=\tau_{(g,0)}$, $S_h:=\tau_{(0,h)}$. Thus $R_g=\tau_{(g,-g)}$, and $D_a$ acts by $\tau_{D_a}$ for each direction $D$ and $a\in\Fo$. As $\bOm$ is compact metrisable, $\bOm$ with its Borel $\sigma$-algebra and $\mu$ is a standard probability space. The group $G$ acts on it by homeomorphisms preserving $\mu$, so $X$ is a $G$-system. Finally let $f_\infty:=\xi_\sff$. For $E_\sff:=(P;(\sff,0))$ with $P(\zeta_1,\overline{\zeta_1})=\zeta_1$ we have $f_\infty=\Xi_{E_\sff}$ and $E_\sff^{(j)}=f_j$.
\end{construction}

The next two lemmas are the analogues of \cite[Lemmas~4.3 and~4.4]{TZ10}. We prove them because the alphabet is different. The third, Lemma~\ref{lem:magic}, is new, and it is where the corner witnesses are used.

\begin{lemma}[Ergodicity]\label{lem:ergodic}
In Construction~\ref{con:limit}, $X$ satisfies \textup{(E)}.
\end{lemma}

\begin{proof}
We show that the averages of each function $\Xi_E$ over the subgroups $\F_p^{s_r}\oplus\F_p^{s_r}$ converge to a constant, and then use Lemma~\ref{lem:density}. Let $E\in\sE$, $r\ge r(E)$, $c_j:=\int\Xi_E\,d\mu_j$ and $c:=\int\Xi_E\,d\mu=\lim_{j\in J}c_j$. By~\eqref{eq:corr}, $c_j=\E_{W_{n_j}}E^{(j)}$. For $\gamma\in\C$ let $\Theta_\gamma(\zeta):=|\E_{g\in\F_p^{s_r}\oplus\F_p^{s_r}}\Xi_E(\tau_g\zeta)-\gamma|$, a continuous function on $\bOm$. By~\eqref{eq:corr} and (A1), $\int\Theta_{c_j}\,d\mu_j\le1/r$. Since $|\Theta_{c_j}-\Theta_c|\le|c_j-c|$, letting $j\to\infty$ in $J$ gives $\int\Theta_c\,d\mu\le1/r$. The finite subgroups $\F_p^{s_r}\oplus\F_p^{s_r}$ increase and exhaust $G$. Hence, as in the proof of Lemma~\ref{lem:iterated}, the averages $\E_{g\in\F_p^{s_r}\oplus\F_p^{s_r}}\Xi_E\circ\tau_g$ converge in $L^2(\mu)$ to $\E(\Xi_E\,|\,\cI(G))$. Therefore $\E(\Xi_E|\cI(G))=\int\Xi_E\,d\mu$. If $F'\colon\bOm\to\D$ is measurable and $\theta>0$, Lemma~\ref{lem:density} gives $E$ with $\|F'-\Xi_E\|_{L^1(\mu)}\le\theta$, whence $\|\E(F'|\cI(G))-\int F'd\mu\|_{L^1(\mu)}\le2\theta$. Thus every bounded $G$-invariant function is constant, and $X$ is ergodic.
\end{proof}

\begin{lemma}[Box norms pass to the limit]\label{lem:limitnorms}
In Construction~\ref{con:limit}, for every $E\in\sE$ and every frame $(D_1,\dots,D_k)\in\cD$,
\[\lim_{j\to\infty,\,j\in J}\bnd{E^{(j)}}{D_1,\dots,D_k}^{2^k}=\tn{\Xi_E}_{D_1,\dots,D_k}^{2^k};\]
in particular $\tn{f_\infty}_{T,S,R}=\lim_{j\in J}\bn{f_j}$.
\end{lemma}

\begin{proof}
We compare both sides with the sampled box averages \eqref{eq:sampledbox}, using (A2) on the finitary side and Lemma~\ref{lem:iterated} on the ergodic side. Fix $E$ and $\mathbf D=(D_1,\dots,D_k)\in\cD$. For $r(E)\le r_1<\dots<r_k$ let
\[A^{\rm erg}_{r_1,\dots,r_k}:=\E_{a_1\in\F_p^{s_{r_1}}}\cdots\E_{a_k\in\F_p^{s_{r_k}}}\int_{\bOm}\Delta_{(D_1)_{a_1}}\cdots\Delta_{(D_k)_{a_k}}\Xi_E\,d\mu .\]
The integrand is continuous. With $\iota_j:=\iota_{\bv^{(j)}}$, the identities~\eqref{eq:corr} give
\[(\Delta_{h_1}\cdots\Delta_{h_k}\Xi_E)(\zeta_z)=(\Delta_{\iota_j(h_1)}\cdots\Delta_{\iota_j(h_k)}E^{(j)})(z)\qquad(h_1,\dots,h_k\in G,\ z\in W_{n_j}),\]
and $\iota_j((D_i)_{a_i})=(D_i)_{a_i\cdot\bv^{(j)}}$ by~\eqref{eq:iota}. Hence the same average with $\mu_j$ in place of $\mu$ equals $A^{\mathbf D}_{r_1,\dots,r_k}(E^{(j)};\bv^{(j)})$, and by vague convergence
\[A^{\rm erg}_{r_1,\dots,r_k}=\lim_{j\in J}A^{\mathbf D}_{r_1,\dots,r_k}\bigl(E^{(j)};\bv^{(j)}\bigr).\]
Let $L^+$ and $L^-$ be the upper and lower limits of $\bnd{E^{(j)}}{D_1,\dots,D_k}^{2^k}$ as $j\to\infty$ in $J$. By (A2),
\begin{equation}\label{eq:transfer}
\bigl|A^{\rm erg}_{r_1,\dots,r_k}-L^\pm\bigr|\le k/r_1\qquad\text{for all }r(E)\le r_1<\dots<r_k .
\end{equation}
By definition, $A^{\rm erg}_{r_1,\dots,r_k}=I_{\Xi_E}(s_{r_1},\dots,s_{r_k})$, where $I_{\Xi_E}$ is the quantity of Lemma~\ref{lem:iterated} for the directions $D_1,\dots,D_k$. The sequence $(s_r)$ is strictly increasing, so a limit as $m_i\to\infty$ through all integers is also the limit along $m_i=s_r$, $r\to\infty$. Moreover, the constraint $r_{i-1}<r_i$ holds for all large $r_i$. Hence, by Lemma~\ref{lem:iterated}, for every $r_1\ge r(E)$ the iterated limit $\lambda(r_1)$ of $A^{\rm erg}_{r_1,\dots,r_k}$, first as $r_k\to\infty$, then as $r_{k-1}\to\infty$, \dots, then as $r_2\to\infty$, exists, and $\lambda(r_1)\to\tn{\Xi_E}_{D_1,\dots,D_k}^{2^k}$ as $r_1\to\infty$. Passing to these limits in~\eqref{eq:transfer} gives $|\lambda(r_1)-L^\pm|\le k/r_1$. Therefore $L^+=L^-=\tn{\Xi_E}_{D_1,\dots,D_k}^{2^k}$. For the last assertion take $E=E_\sff$ and $\mathbf D=(T,S,R)$.
\end{proof}

\begin{lemma}[The limit system is pairwise quasirandom]\label{lem:magic}
In Construction~\ref{con:limit}, $X$ satisfies \textup{(Z)}.
\end{lemma}

\begin{proof}
Let $\pi=(D_1,D_2)\in\Pi$ and $Y_\pi:=Y_{D_1}\vee Y_{D_2}$, where $Y_D=\cI(D)$ are the invariant factors of $X$. We show that $Z_{D_1,D_2}(X)=Y_\pi$. For $\pi=(T,S),(S,R),(R,T)$ this is (Z). By Proposition~\ref{prop:TZ}(d), $Y_\pi\subseteq Z_{D_1,D_2}(X)$. For the reverse inclusion we first show that
\begin{equation}\label{eq:cornerlimit}
\tn{F'}_{D_1,D_2}^4\le\|\E(F'\,|\,Y_\pi)\|_{L^1(\mu)}\qquad\text{for every measurable }F'\colon\bOm\to\D .
\end{equation}
Consider first $F'=\Xi_E$, $E\in\sE$, and let $\alpha:=\xi_{\ell^{\pi,1}_E}$ and $\beta:=\xi_{\ell^{\pi,2}_E}$, continuous functions $\bOm\to\D$. Let $a\in\Fo$. The set $\bOm_a:=\{\zeta\in\bOm:\zeta((D_2)_a)_{\ell^{\pi,1}_E}=\zeta(0)_{\ell^{\pi,1}_E}\}$ is closed, and by~\eqref{eq:corr}, \eqref{eq:iota} and Lemma~\ref{lem:interpretation}(b), $\zeta_z\in\bOm_a$ for every $z\in W_{n_j}$. Hence $\mu_j(\bOm_a)=1$ for all $j$, and $\mu(\bOm_a)\ge\limsup_{j\in J}\mu_j(\bOm_a)=1$. Thus $\alpha\circ\tau_{(D_2)_a}=\alpha$ $\mu$-almost everywhere for every $a\in\Fo$. As $D_2$ is countable, $\alpha$ agrees $\mu$-almost everywhere with a $D_2$-invariant function, that is, $\alpha$ is $Y_{D_2}$-measurable. Likewise $\beta$ is $Y_{D_1}$-measurable. By~\eqref{eq:corr} and Lemma~\ref{lem:interpretation}(b),
\[\int\Xi_E\,\alpha\,\beta\,d\mu_j=\E_{z\in W_{n_j}}E^{(j)}(z)\,(\ell^{\pi,1}_E)^{(j)}(z)\,(\ell^{\pi,2}_E)^{(j)}(z)\ge\bnd{E^{(j)}}{D_1,D_2}^4 .\]
As $j\to\infty$ in $J$, the left side tends to $\int\Xi_E\alpha\beta\,d\mu$ (the integrand is continuous), and the right side tends to $\tn{\Xi_E}^4_{D_1,D_2}$ by Lemma~\ref{lem:limitnorms}, since $(D_1,D_2)\in\cD$. As $\alpha\beta$ is bounded by one and $Y_\pi$-measurable,
\[\tn{\Xi_E}_{D_1,D_2}^4\le\int\Xi_E\,\alpha\,\beta\,d\mu=\int\E(\Xi_E\,|\,Y_\pi)\,\alpha\,\beta\,d\mu\le\bigl\|\E(\Xi_E\,|\,Y_\pi)\bigr\|_{L^1(\mu)} .\]
For general $F'$ and $\theta>0$ choose $E$ with $\|F'-\Xi_E\|_{L^1(\mu)}\le\theta$ (Lemma~\ref{lem:density}). By Corollary~\ref{cor:lipschitz} and the $L^1$-contractivity of conditional expectation, $\tn{F'}^4_{D_1,D_2}\le\|\E(F'|Y_\pi)\|_{L^1(\mu)}+5\theta$, and letting $\theta\to0$ gives \eqref{eq:cornerlimit}.

Now let $F'$ be bounded and $Z_{D_1,D_2}(X)$-measurable, and put $F'':=F'-\E(F'\,|\,Y_\pi)$. Since $Y_\pi\subseteq Z_{D_1,D_2}(X)$, the function $F''$ is $Z_{D_1,D_2}(X)$-measurable. By~\eqref{eq:cornerlimit}, applied to a multiple of $F''$, and $\E(F''|Y_\pi)=0$, we have $\tn{F''}_{D_1,D_2}=0$, so $\E(F''\,|\,Z_{D_1,D_2}(X))=0$ by Proposition~\ref{prop:TZ}(d). Hence $F''=0$, that is, $F'$ is $Y_\pi$-measurable. Thus $Z_{D_1,D_2}(X)=Y_\pi$.
\end{proof}

\subsection{Conclusion of the proof}\label{ssec:conclusion}
The next proposition transfers the conclusion of Theorem~\ref{thm:mainfull} for the limit system back to the functions $f_j$.

\begin{proposition}[From $1\%$ to $99\%$]\label{prop:return}
Let $0<\delta\le1$, and for $j\ge1$ let $n_j\ge1$ and $f_j\colon W_{n_j}\to\D$ with $\bn{f_j}\ge\delta$. Then there exist $\kappa>0$ and an infinite set $J\subseteq\N$ with the following property. For every $\tau>0$ and every sufficiently large $j\in J$ there is $\psi_j\colon W_{n_j}\to\D$ such that
\begin{enumerate}[(i)]
\item $\bigl|\E_{z\in W_{n_j}}f_j(z)\,\psi_j(z)\bigr|\ge\kappa/2$;
\item $\bn{\psi_j}^8\ge1-\tau$.
\end{enumerate}
\end{proposition}

\begin{proof}
Apply Construction~\ref{con:limit} to the sequence $(f_j)$, and let $J$, $\mu$, $X$, $f_\infty$ be as there. By Lemmas~\ref{lem:ergodic}, \ref{lem:limitnorms} and~\ref{lem:magic}, $X$ satisfies (E) and (Z), and $\tn{f_\infty}_{T,S,R}=\lim_{j\in J}\bn{f_j}\ge\delta>0$. Theorem~\ref{thm:mainfull}, applied to $f=f_\infty$, gives a measurable $\Psi_0\colon X\to S^1$ with $\tn{\Psi_0}_{T,S,R}=1$ and $\int f_\infty\,\bar\Psi_0\,d\mu\ne0$. Put $\Psi:=\bar\Psi_0$. Then $|\Psi|=1$, $\tn\Psi_{T,S,R}=1$, since box seminorms are invariant under complex conjugation, and $\kappa:=|\int f_\infty\Psi\,d\mu|>0$.

We transfer the correlation with $\Psi$ to the functions $f_j$. Let $\tau>0$ and $\tau':=\min\{\kappa/4,\tau/9\}$. By Lemma~\ref{lem:density} there is $E^\Psi\in\sE$ with $\|\Xi_{E^\Psi}-\Psi\|_{L^1(\mu)}\le\tau'$. As $f_\infty$ is bounded by one, $|\int f_\infty\Xi_{E^\Psi}\,d\mu|\ge\kappa-\tau'$. For $j\in J$ let $\psi_j:=(E^\Psi)^{(j)}$. By~\eqref{eq:corr},
\[\int f_\infty\,\Xi_{E^\Psi}\,d\mu_j=\E_{z\in W_{n_j}}f_j(z)\,\psi_j(z),\]
and since $f_\infty\Xi_{E^\Psi}$ is continuous on $\bOm$, vague convergence gives $|\E_{z\in W_{n_j}}f_j(z)\psi_j(z)|\ge\kappa-2\tau'\ge\kappa/2$ for all sufficiently large $j\in J$. This is (i).

Finally, by Lemma~\ref{lem:limitnorms} with $\mathbf D=(T,S,R)$ and Corollary~\ref{cor:lipschitz}, $\bn{\psi_j}^8\to\tn{\Xi_{E^\Psi}}_{T,S,R}^8\ge\tn\Psi_{T,S,R}^8-8\tau'=1-8\tau'$. Hence, for all sufficiently large $j\in J$, $\bn{\psi_j}^8\ge1-9\tau'\ge1-\tau$, which is (ii).
\end{proof}

We can now conclude the proof of Theorem~\ref{thm:comb}.

\begin{proof}[Proof of Theorem~\ref{thm:comb}]
Suppose that the theorem fails for some $\delta\in(0,1]$. Then for every $j\ge1$ there are $n_j\ge1$ and $f_j\colon W_{n_j}\to\D$ with $\bn{f_j}\ge\delta$ and $|\E_{W_{n_j}}f_j\overline\phi|<1/j$ for every $\phi\in\sP(W_{n_j})$. Let $\kappa$ and $J$ be as in Proposition~\ref{prop:return}, and let $\tau:=\eps_0(p,\kappa/8)$ be given by Theorem~\ref{thm:99}(i). For all sufficiently large $j\in J$, Proposition~\ref{prop:return} provides $\psi_j$, and Theorem~\ref{thm:99}(i), applied to $\psi_j$ by Proposition~\ref{prop:return}(ii), provides $\phi_j\in\sP(W_{n_j})$ with $\|\psi_j-\phi_j\|_{L^1(W_{n_j})}\le\kappa/8$. By Proposition~\ref{prop:return}(i),
\[\bigl|\E_{W_{n_j}}f_j\,\phi_j\bigr|\ge\kappa/2-\kappa/8=3\kappa/8 .\]
As $\overline{\phi_j}$ is again a box phase, this contradicts the choice of $f_j$ as soon as $j>8/(3\kappa)$.
\end{proof}

\section{The \texorpdfstring{$99\%$}{99\%} inverse theorem}\label{ssec:99}
In this section we prove the $99\%$ inverse theorem, which we used in the proof of Theorem~\ref{thm:comb}. Throughout, $p$ is a fixed prime. Outside Theorem~\ref{thm:99}, $n\ge1$ is fixed. We first describe the exact solutions of the equation attached to the directions $T$, $S$, $R$ (Proposition~\ref{prop:exact}). The proof of (i) is a robust version of that argument.

\begin{theorem}[$99\%$ inverse theorem and box phases]\label{thm:99}
Let $p$ be a prime.
\begin{enumerate}[(i)]
\item \textup{(}$99\%$ inverse theorem\textup{)} For every $\eta>0$ there is $\eps_0=\eps_0(p,\eta)>0$ such that for every $n\ge1$ and every $\psi\colon\F_p^n\times\F_p^n\to\C$ with $|\psi|\le1$ and $\|\psi\|_\square^8\ge1-\eps_0$ there is a box phase $\phi$ with $\E_{x,y}|\psi(x,y)-\phi(x,y)|\le\eta$.
\item \textup{(}Box phases\textup{)} For $\psi\colon\F_p^n\times\F_p^n\to S^1$ the following are equivalent: $\psi$ is a box phase; $\prod_\eps\cj^{\,3-|\eps|}\psi(z+\eps_1(g,0)+\eps_2(0,h)+\eps_3(k,-k))=1$ for all $z,g,h,k$; $\|\psi\|_\square=1$.
\end{enumerate}
\end{theorem}

\begin{remark}\label{rem:99}
Part (ii) is the analogue, for the box norm, of the description of phase polynomials as exponentials of polynomials \cite[Lemma~1.2]{TZ10}. The content of (i) is the uniformity of $\eps_0$ in $n$. Indeed, for fixed $p$ and $n$ the statement is trivial by compactness. Part (i) is also a special case of a stability theorem of Austin \cite[Corollary~C$'$]{Au13a}, combined with (ii). Austin's proof uses compactness arguments and gives no explicit $\eps_0$. This is enough for the proof of Theorem~\ref{thm:comb}, which gives no explicit value of $\eps(p,\delta)$ in any case. For completeness we include a self-contained proof of (i). It also gives the explicit value $\eps_0(p,\eta)=(\eta/1300)^2$, which does not depend on $p$.
\end{remark}

\subsection{Two stability lemmas}
For $F,G\colon V_n\to S^1$ and $a\in V_n$ put
\[d(F,G):=\min_{\kappa\in S^1}\E_{t\in V_n}|F(t)-\kappa\,G(t)|,\qquad(\tau_aF)(t):=F(t+a).\]
Thus $d$ is the $L^1$ distance modulo constants. It is symmetric and satisfies the triangle inequality. For $H,K\colon V_n\to S^1$ one checks directly that
\begin{gather*}
d(\tau_aF,\tau_aG)=d(F,G)=d(\overline F,\overline G),\\
d(FH,GK)\le d(F,G)+d(H,K),\qquad d(FH,GH)=d(F,G).
\end{gather*}

\begin{lemma}[Two stability lemmas]\label{lem:stab}
\begin{enumerate}[(a)]
\item \textup{(}Self-correction modulo constants\textup{)} Let $C_s\colon V_n\to S^1$ for $s\in V_n$, and put
\[\rho(s,s'):=d\bigl(C_{s+s'},\,\tau_{s'}C_s\cdot C_{s'}\bigr)\qquad(s,s'\in V_n).\]
If $\E_{s,s'}\rho(s,s')\le\eps_1$, then there are $C^*_s\colon V_n\to S^1$, $s\in V_n$, with
\[\E_s\,d(C_s,C^*_s)\le3\eps_1\qquad\text{and}\qquad d\bigl(C^*_{s+s'},\,\tau_{s'}C^*_s\cdot C^*_{s'}\bigr)\le6\eps_1\quad\text{for all }s,s'\in V_n.\]
\item \textup{(}Cocycles with uniformly small defect\textup{)} Let $\lambda\colon V_n\times V_n\to S^1$ and $0\le\eta\le\frac12$ satisfy
\[\bigl|\lambda(x,y)\,\lambda(x+y,z)-\lambda(y,z)\,\lambda(x,y+z)\bigr|\le\eta\qquad(x,y,z\in V_n).\]
Then there is $\lambda_0\colon V_n\times V_n\to S^1$ with $|\lambda-\lambda_0|\le\pi\eta/2$ and
\[\lambda_0(x,y)\,\lambda_0(x+y,z)=\lambda_0(y,z)\,\lambda_0(x,y+z)\qquad(x,y,z\in V_n).\]
\end{enumerate}
\end{lemma}

\begin{proof}
(a) This is the self-correction of \cite{BLR93}, carried out modulo constants. For $r,s\in V_n$ put
\[w_r(s):=\tau_{-r}\bigl(C_{s+r}\,\overline{C_r}\bigr).\]
By the properties of $d$, $d(C_s,w_r(s))=d(\tau_rC_s\cdot C_r,\,C_{s+r})=\rho(s,r)$. Let $r,u\in V_n$ and $r':=r+u$. Then $\tau_{r'}w_{r'}(s)=C_{s+r'}\,\overline{C_{r'}}$ and
\[\tau_{r'}w_r(s)=\tau_u\bigl(C_{s+r}\,\overline{C_r}\bigr)=\bigl(\tau_uC_{s+r}\cdot C_u\bigr)\,\overline{\bigl(\tau_uC_r\cdot C_u\bigr)},\]
so that
\[d\bigl(w_r(s),w_{r'}(s)\bigr)\le d\bigl(\tau_uC_{s+r}\cdot C_u,\,C_{s+r'}\bigr)+d\bigl(\tau_uC_r\cdot C_u,\,C_{r'}\bigr)=\rho(s+r,u)+\rho(r,u).\]
For fixed $s$, as $(r,u)$ runs through $V_n\times V_n$, so do $(r,r')$, $(s+r,u)$ and $(r,u)$. Hence $\E_{r,r'}\,d(w_r(s),w_{r'}(s))\le2\eps_1$ for every $s$. Choose $r_s\in V_n$ with $\E_r\,d(w_{r_s}(s),w_r(s))\le2\eps_1$, and put $C^*_s:=w_{r_s}(s)$. Then
\[\E_s\,d(C_s,C^*_s)\le\E_{s,r}\bigl[d(C_s,w_r(s))+d(w_r(s),C^*_s)\bigr]\le\eps_1+2\eps_1 .\]
Finally, the definitions give $w_r(s+s')=\tau_{s'}w_{s'+r}(s)\cdot w_r(s')$ for all $r\in V_n$. Hence
\[d\bigl(C^*_{s+s'},\,\tau_{s'}C^*_s\cdot C^*_{s'}\bigr)\le d\bigl(C^*_{s+s'},w_r(s+s')\bigr)+d\bigl(w_{s'+r}(s),C^*_s\bigr)+d\bigl(w_r(s'),C^*_{s'}\bigr).\]
The left side does not depend on $r$, and averaging over $r$ gives the bound $6\eps_1$.

(b) For $m\colon V_n^2\to\R$ and $m'\colon V_n^3\to\R$ define $\partial m\colon V_n^3\to\R$ and $\partial m'\colon V_n^4\to\R$ by
\begin{gather*}
\partial m(x,y,z):=m(y,z)-m(x+y,z)+m(x,y+z)-m(x,y),\\
\partial m'(w,x,y,z):=m'(x,y,z)-m'(w+x,y,z)+m'(w,x+y,z)-m'(w,x,y+z)+m'(w,x,y).
\end{gather*}
One checks directly that $\partial\partial m=0$. Write $\lambda=\e(l)$ with $l\colon V_n^2\to\R$. Then
\[\bigl|\e\bigl(\partial l(x,y,z)\bigr)-1\bigr|=\bigl|\lambda(y,z)\,\lambda(x,y+z)-\lambda(x,y)\,\lambda(x+y,z)\bigr|\le\eta .\]
Since $|\e(\theta)-1|\ge4\|\theta\|_{\R/\Z}$, we can write $\partial l=\nu+\zeta$ with $\nu$ integer valued and $|\zeta|\le\eta/4$. Now $\partial\nu=-\partial\zeta$ is integer valued and bounded by $5\eta/4<1$. Hence $\partial\zeta=0$. Put $\beta(x,y):=\E_w\,\zeta(w,x,y)$, so that $|\beta|\le\eta/4$. Averaging the identity $\partial\zeta(w,x,y,z)=0$ over $w$ gives $\zeta=\partial\beta$. Thus $\lambda_0:=\e(l-\beta)$ satisfies $\e(\partial(l-\beta))=\e(\nu)=1$, which is the required identity, and $|\lambda-\lambda_0|=|1-\e(\beta)|\le2\pi|\beta|\le\pi\eta/2$.
\end{proof}

\subsection{Two-cocycles of \texorpdfstring{$\F_p^n$}{Fp\textasciicircum n}}
A $2$-cocycle of $V_n$ with values in $S^1$ is a function $\sigma\colon V_n\times V_n\to S^1$ with $\sigma(x,y)\sigma(x+y,z)=\sigma(y,z)\sigma(x,y+z)$ for all $x,y,z\in V_n$. It is a \emph{coboundary} if it has the form $a(x)a(y)\overline{a(x+y)}$ for some $a\colon V_n\to S^1$. The following lemma is Lemma~\ref{lem:alt} for $V=V_n$, written multiplicatively. It is the classical description of the Schur multiplier $H^2(V_n,S^1)$ by alternating bicharacters \cite[\S V.6]{Br82}, \cite{Ka87}.

\begin{lemma}[Cocycles of $\F_p^n$]\label{lem:cocycles}
Every $2$-cocycle $\sigma\colon V_n\times V_n\to S^1$ has the form
\[\sigma(x,y)=\e(N(x,y))\,a(x)\,a(y)\,\overline{a(x+y)}\]
with $N\colon V_n\times V_n\to\F_p$ bilinear and $a\colon V_n\to S^1$. Here $N$ can be any half of the alternating form $\omega$ with $\sigma(x,y)\overline{\sigma(y,x)}=\e(\omega(x,y))$. For odd $p$ one can take $N=\frac12\omega$.
\end{lemma}

\begin{proof}
Write $\sigma=\e(c)$ with $c\colon V_n\times V_n\to\T$. Then $c$ satisfies the hypothesis of Lemma~\ref{lem:alt}, with $\Alt(c)=\omega$. Hence Lemma~\ref{lem:alt} gives the claim with $a:=\e(\vartheta)$.
\end{proof}

\subsection{Exact solutions}

\begin{proposition}[Exact solutions are box phases]\label{prop:exact}
Let $\psi\colon W_n\to S^1$ satisfy $\Delta_{T_g}\Delta_{S_h}\Delta_{R_k}\psi\equiv1$ for all $g,h,k\in V_n$. Then $\psi$ is a box phase.
\end{proposition}

\begin{proof}
We pass to the coordinates $(x,t)$ with $t=x+y$ and separate the variables. We then show that the resulting twist is a $2$-cocycle, and integrate, first in $t$ and then in $x$. For $s\in V_n$ define
\begin{equation}\label{eq:Ms}
M_s(x,t):=\Delta_{T_s}\psi(x,t-x)=\psi(x+s,t-x)\,\overline{\psi(x,t-x)}\qquad(x,t\in V_n).
\end{equation}
In the coordinates $(x,t)$, $t=x+y$, translation by $S_h$ is $(x,t)\mapsto(x,t+h)$ and translation by $R_k$ is $(x,t)\mapsto(x+k,t)$. Hence the hypothesis, read at the point $(x,t-x)$, says that $M_s(x+k,t+h)\overline{M_s(x+k,t)}\,\overline{M_s(x,t+h)}M_s(x,t)=1$ for all $x,t,h,k$. Taking the point $(0,0)$ and the shifts $k=x$, $h=t$ gives $M_s(x,t)=M_s(x,0)\,M_s(0,t)\,\overline{M_s(0,0)}$ (compare the change of variables in \cite[Example~1.4]{Au13a}). Thus, with $A_s(x):=M_s(x,0)\overline{M_s(0,0)}$ and $C_s(t):=M_s(0,t)$, we have
\begin{equation}\label{eq:sep}
M_s(x,t)=A_s(x)\,C_s(t)\qquad(s,x,t\in V_n).
\end{equation}

Next we compute the twist. Let $s,s'\in V_n$ and $(x,y)\in W_n$, and put $t=x+y$. Since $|\psi|=1$, we have $\Delta_{T_{s+s'}}\psi(x,y)=\Delta_{T_s}\psi(x+s',y)\,\Delta_{T_{s'}}\psi(x,y)$. The point $(x+s',y)$ has $(x+y)$-coordinate $t+s'$. Hence
\[M_{s+s'}(x,t)=M_s(x+s',t+s')\,M_{s'}(x,t)\qquad(x,t\in V_n).\]
Inserting~\eqref{eq:sep} and separating the variables, we obtain
\[C_{s+s'}(t)\,\overline{C_s(t+s')\,C_{s'}(t)}=A_s(x+s')\,A_{s'}(x)\,\overline{A_{s+s'}(x)}\qquad\text{for all }x,t\in V_n .\]
The left side does not depend on $x$, and the right side does not depend on $t$. Hence both sides equal a constant $\lambda(s,s')\in S^1$. Put $\sigma(x,y):=\lambda(y,x)$. Then
\begin{equation}\label{eq:Cmult}
C_x(t)\,C_y(t+x)=\overline{\sigma(x,y)}\,C_{x+y}(t)\qquad(x,y,t\in V_n).
\end{equation}

We claim that $\sigma$ is a $2$-cocycle. Let $x,y,z,t\in V_n$. Applying~\eqref{eq:Cmult} first to $(x,y)$ at $t$ and then to $(x+y,z)$ at $t$ gives $C_x(t)C_y(t+x)C_z(t+x+y)=\overline{\sigma(x,y)\sigma(x+y,z)}\,C_{x+y+z}(t)$. Applying it first to $(y,z)$ at $t+x$ and then to $(x,y+z)$ at $t$ expresses the same product as $\overline{\sigma(y,z)\sigma(x,y+z)}\,C_{x+y+z}(t)$. Since $C_{x+y+z}(t)\ne0$, it follows that $\sigma$ is a $2$-cocycle.

We now integrate in $t$. By Lemma~\ref{lem:cocycles}, $\sigma(x,y)=\e(N(x,y))a(x)a(y)\overline{a(x+y)}$ with $N$ bilinear and $a\colon V_n\to S^1$. Put $C'_x:=a(x)\,C_x$. Multiplying~\eqref{eq:Cmult} by $a(x)a(y)$, we obtain
\[C'_x(t)\,C'_y(t+x)=\e(-N(x,y))\,C'_{x+y}(t)\qquad(x,y,t\in V_n).\]
Take $y:=-x-t$ and put $b_0(w):=C'_{-w}(w)$. Then $C'_y(t+x)=b_0(t+x)$ and $C'_{x+y}(t)=C'_{-t}(t)=b_0(t)$. Moreover, $-N(x,-x-t)=N(x,x)+N(x,t)$. Hence
\[C'_x(t)=\e(N(x,x))\,\e(N(x,t))\,b_0(t)\,\overline{b_0(t+x)}\qquad(x,t\in V_n),\]
that is,
\[C_s(t)=\overline{a(s)}\,\e(N(s,s))\,\e(N(s,t))\,b_0(t)\,\overline{b_0(t+s)}\qquad(s,t\in V_n).\]

Finally we integrate in $x$. By~\eqref{eq:Ms} and the definition of $C_s$, we have $\psi(s,t)\overline{\psi(0,t)}=M_s(0,t)=C_s(t)$ for all $s,t\in V_n$. Taking $(s,t)=(x,y)$ in the formula for $C_s$ just obtained, we get
\[\psi(x,y)=\psi(0,y)\,\overline{a(x)}\,\e(N(x,x))\,\e(N(x,y))\,b_0(y)\,\overline{b_0(x+y)} .\]
Thus $\psi(x,y)=a_1(x)\,b_1(y)\,c_1(x+y)\,\e(N(x,y))$, where $N$ is bilinear and $a_1,b_1,c_1\colon V_n\to S^1$ are given by $a_1(x):=\overline{a(x)}\e(N(x,x))$, $b_1(y):=\psi(0,y)\,b_0(y)$ and $c_1:=\overline{b_0}$. Hence $\psi$ is a box phase.
\end{proof}

We can now prove Theorem~\ref{thm:99}.

\begin{proof}[Proof of Theorem~\ref{thm:99}\textup{(ii)}]
If $\psi$ is a box phase, then $\Delta_{T_g}\Delta_{S_h}\Delta_{R_k}\psi\equiv1$ by Lemma~\ref{lem:phases}(a). Averaging gives $\bn\psi=1$. If $\bn\psi=1$, then $\E_{z,g,h,k}\Delta_{T_g}\Delta_{S_h}\Delta_{R_k}\psi(z)=1$. Each term is a complex number of modulus one, and every term has positive weight. Hence every term equals $1$. Finally, if $\Delta_{T_g}\Delta_{S_h}\Delta_{R_k}\psi\equiv1$, then $\psi$ is a box phase by Proposition~\ref{prop:exact}.
\end{proof}

\begin{proof}[Proof of Theorem~\ref{thm:99}\textup{(i)}]
We show that $\eps_0:=(\eta/1300)^2$ works. Let $\psi\colon W_n\to\D$ and $\eps:=1-\bn\psi^8$. Each term of the average defining $\bn\psi^8$ has modulus at most $|\psi(z)|$, so $\E_{W_n}|\psi|\ge1-\eps$. Let $f:=\psi/|\psi|$, with $f:=1$ where $\psi=0$. Then $\E_{W_n}|\psi-f|=1-\E_{W_n}|\psi|\le\eps$, and Lemma~\ref{lem:box-basic}(d) gives $1-\bn f^8\le9\eps$. Put
\[\alpha:=\bigl(2-2\bn f^8\bigr)^{1/2}\le(18\eps)^{1/2}.\]
We show below that there is a box phase $\phi$ with $\E_{W_n}|f-\phi|\le288\,\alpha$. Then
\[\E_{W_n}|\psi-\phi|\le\eps+288\,(18\eps)^{1/2}\le1300\,\eps^{1/2},\]
which is at most $\eta$ if $\eps\le\eps_0$.

If $\alpha>1/144$, every box phase $\phi$ satisfies $\E_{W_n}|f-\phi|\le2<288\,\alpha$. So let $\alpha\le1/144$. In this case the proof gives the bound $142\,\alpha$. Define $M_s$ by~\eqref{eq:Ms}, with $\psi$ replaced by $f$. As in the proof of Proposition~\ref{prop:exact},
\begin{equation}\label{eq:stab-M}
M_{s+s'}(x,t)=M_s(x+s',t+s')\,M_{s'}(x,t)\qquad(s,s',x,t\in V_n).
\end{equation}

\emph{Separation of variables.} Apply Lemma~\ref{lem:box-basic}(e) with $(D_1,D_2)=(R,S)$, so that $\theta(x,t)=(x,t-x)$. Since $|M_s|=1$, we obtain
\[\E_{x',t'}\,\E_{x,t}\bigl|M_s(x,t)-M_s(x,t')\,\overline{M_s(x',t')}\,M_s(x',t)\bigr|^2=2-2\bnd{\Delta_{T_s}f}{R,S}^4=:2\delta_s .\]
Choose $(x',t')$ for which the inner average is at most $2\delta_s$, and put
\[A_s(x):=M_s(x,t')\,\overline{M_s(x',t')},\qquad C_s(t):=M_s(x',t).\]
By the Cauchy--Schwarz inequality,
\begin{equation}\label{eq:stab-es}
e_s:=\E_{x,t}\bigl|M_s(x,t)-A_s(x)\,C_s(t)\bigr|\le(2\delta_s)^{1/2}.
\end{equation}
By Lemma~\ref{lem:box-basic}(a),(c), $\E_s\delta_s=1-\bn f^8$, so $\E_se_s\le\alpha$.

\emph{Self-correction.} Insert~\eqref{eq:stab-es} for $s+s'$, $s$ and $s'$ into~\eqref{eq:stab-M}, and divide by $A_{s+s'}(x)\,C_s(t+s')\,C_{s'}(t)$, as in the proof of Proposition~\ref{prop:exact}. With
\[K(x):=A_s(x+s')\,A_{s'}(x)\,\overline{A_{s+s'}(x)}\]
this gives
\[\E_{x,t}\bigl|C_{s+s'}(t)\,\overline{C_s(t+s')\,C_{s'}(t)}-K(x)\bigr|\le e_{s+s'}+e_s+e_{s'} .\]
Fixing a suitable $x$, we obtain
\[d\bigl(C_{s+s'},\,\tau_{s'}C_s\cdot C_{s'}\bigr)\le e_{s+s'}+e_s+e_{s'}\qquad(s,s'\in V_n).\]
Hence Lemma~\ref{lem:stab}(a) applies with $\eps_1=3\alpha$. It provides $C^*_s$ with $\E_s\,d(C_s,C^*_s)\le9\alpha$, and constants $\lambda(s,s')\in S^1$ with
\begin{equation}\label{eq:stab-lam}
\E_t\bigl|C^*_{s+s'}(t)-\lambda(s,s')\,C^*_s(t+s')\,C^*_{s'}(t)\bigr|\le18\,\alpha\qquad(s,s'\in V_n).
\end{equation}

\emph{The cocycle.} As in the proof of Proposition~\ref{prop:exact}, expand $C^*_{s+s'+s''}(t)$ in two ways using~\eqref{eq:stab-lam}: via the pairs $(s+s',s'')$ and $(s,s')$, and via the pairs $(s,s'+s'')$ and $(s',s'')$. Each expansion has error at most $36\alpha$, and the two expansions differ only in the constants. Hence
\[\bigl|\lambda(s,s')\,\lambda(s+s',s'')-\lambda(s',s'')\,\lambda(s,s'+s'')\bigr|\le72\,\alpha\le\tfrac12\qquad(s,s',s''\in V_n).\]
By Lemma~\ref{lem:stab}(b) and Lemma~\ref{lem:cocycles}, there are a bilinear form $N\colon V_n\times V_n\to\F_p$ and $a\colon V_n\to S^1$ with
\[\bigl|\lambda(s,s')-\e(N(s,s'))\,a(s)\,a(s')\,\overline{a(s+s')}\bigr|\le36\pi\,\alpha\qquad(s,s'\in V_n).\]
Put $C^\circ_s:=a(s)\,C^*_s$. By~\eqref{eq:stab-lam}, and since $18+36\pi\le132$,
\begin{equation}\label{eq:stab-Cc}
\E_t\bigl|C^\circ_{s+s'}(t)-\e(N(s,s'))\,C^\circ_s(t+s')\,C^\circ_{s'}(t)\bigr|\le132\,\alpha\qquad(s,s'\in V_n).
\end{equation}

\emph{Integration in $t$.} Average~\eqref{eq:stab-Cc} over $(s,s')$ and substitute $s'=v-r$, $t=r$. Fix $r_0$ such that the resulting average over $(s,v)$ with $r=r_0$ is at most $132\alpha$, and put $\beta(u):=C^\circ_{u-r_0}(r_0)$. Since $N$ is bilinear, we obtain
\begin{equation}\label{eq:stab-t}
\E_{s,v}\bigl|C^\circ_s(v)-\e\bigl(N(s,r_0)-N(s,v)\bigr)\,\beta(s+v)\,\overline{\beta(v)}\bigr|\le132\,\alpha .
\end{equation}

\emph{Integration in $x$.} Let $\gamma_s\in S^1$ attain $d(C_s,C^*_s)$, and put
\[A'_s(x):=\gamma_s\,\overline{a(s)}\,\e(N(s,r_0))\,A_s(x).\]
By~\eqref{eq:stab-es}, \eqref{eq:stab-t} and $\E_s\,d(C_s,C^*_s)\le9\alpha$,
\[\E_{s,x,t}\bigl|M_s(x,t)-A'_s(x)\,\e(-N(s,t))\,\beta(s+t)\,\overline{\beta(t)}\bigr|\le\alpha+9\alpha+132\alpha=142\,\alpha .\]
Fix $x_0$ such that the average over $(s,t)$ with $x=x_0$ is at most $142\alpha$. Since $f(x_0+s,t-x_0)=M_s(x_0,t)\,f(x_0,t-x_0)$, the substitution $s=x-x_0$, $t=x_0+y$ gives $\E_{x,y}|f(x,y)-\phi(x,y)|\le142\,\alpha$ for the box phase
\[\phi(x,y):=a_1(x)\,b_1(y)\,\beta(x+y)\,\e(-N(x,y)),\]
where
\[a_1(x):=A'_{x-x_0}(x_0)\,\e\bigl(N(x_0,x_0)-N(x,x_0)\bigr),\qquad b_1(y):=f(x_0,y)\,\overline{\beta(x_0+y)}\,\e(N(x_0,y)).\qedhere\]
\end{proof}
\section{Quasirandom group actions from the correspondence principle}\label{sec:general}
In \S\S\ref{sec:sampling}--\ref{ssec:proofcomb} the alphabet is closed under the corner witnesses of Lemma~\ref{lem:cornerw}. In the limit these witnesses give hypothesis (Z) (Lemma~\ref{lem:magic}). In this section we close the alphabet under the witnesses of the elementary inverse theorem for independent families of subgroups (Lemma~\ref{lem:indwitness}). The construction then produces ergodic actions of $(\F_p^\omega)^k$ which are quasirandom for every independent family of sums of members of a given frame of directions. In other words, the limit systems satisfy hypothesis (Q) of \cite[Definition~7.6]{partI} (Theorem~\ref{thm:corrQ}). This is the statement on general frames of directions made in \cite[\S1.3]{partI}. For $k+1$ directions in general position, \cite[Corollary~7.9]{partI} then describes the box factor of the limit system (Corollary~\ref{cor:corrgp}). The only new argument is Lemma~\ref{lem:corrQR}, the analogue of Lemma~\ref{lem:magic}. The other steps are those of \S\S\ref{sec:sampling}--\ref{ssec:proofcomb}, and we only list the changes.

\subsection{Quasirandom families and witnesses}\label{ssec:families}
In this subsection a countable abelian group $\Gamma$ acts on a standard probability space $(X,\mu)$, and $\cI(D)$ denotes the $\sigma$-algebra of the $D$-invariant sets, for $D\le\Gamma$.

\begin{definition}[Quasirandom and independent families {\cite[Definition~7.6]{partI}}]\label{def:QRfamily}
Let $D_1,\dots,D_m\le\Gamma$, $m\ge1$. The system $X$ is \emph{$(D_1,\dots,D_m)$-quasirandom}, or \emph{$(D_1,\dots,D_m)$-QR}, if
\[Z_{D_1,\dots,D_m}(X)=\cI(D_1)\vee\dots\vee\cI(D_m).\]
The family $(D_1,\dots,D_m)$ is \emph{independent} if the sum $D_1+\dots+D_m$ is direct, that is, if $d_1+\dots+d_m=0$ with $d_j\in D_j$ implies $d_1=\dots=d_m=0$.
\end{definition}

The inclusion $\supseteq$ always holds by Proposition~\ref{prop:TZ}(d), and neither side depends on the order of $D_1,\dots,D_m$. For $m=2$ this is the notion of \cite[\S1.3]{partI} recalled in \S\ref{ssec:ergodicinverse}. Hypothesis (Q) of \cite[Definition~7.6]{partI} concerns a frame $\fr=(H_1,\dots,H_d)$ of subgroups of $\Gamma$. It asks that $X$ be $(H_{B_1},\dots,H_{B_m})$-QR for every independent family $(H_{B_1},\dots,H_{B_m})$ of sums $H_B:=\sum_{i\in B}H_i$, where $m\ge2$ and $B_1,\dots,B_m\subseteq[d]$ are non-empty and pairwise disjoint.

For an independent family of subgroups of a finite abelian group, the inverse theorem for the box norm is elementary. For two subgroups this is the argument of Lemma~\ref{lem:cornerw}. For a finite abelian group $Z$, subgroups $D_1,\dots,D_m\le Z$ and $f\colon Z\to\C$ we write
\begin{align*}
\|f\|^{2^m}_{D_1,\dots,D_m}&:=\E_{x\in Z}\,\E_{h_1\in D_1,\dots,h_m\in D_m}\Delta_{h_1}\cdots\Delta_{h_m}f(x)\\
&=\E_{x\in Z}\,\E_{h_1\in D_1,\dots,h_m\in D_m}\prod_{\eps\in\{0,1\}^m}\cj^{\,m-|\eps|}f(x+\eps_1h_1+\dots+\eps_mh_m),
\end{align*}
where $\Delta_hf(x):=f(x+h)\overline{f(x)}$. This is the box norm of \cite[(1.2)]{partI}. For $Z=W_n$ and directions $D_i$ it is the norm of Definition~\ref{def:boxdir}. As in Lemma~\ref{lem:box-basic}(a), it is the box seminorm along $D_1,\dots,D_m$ for the action of $Z$ on itself by translations. In particular, the average is a non-negative real number.

\begin{lemma}[Witnesses for independent families]\label{lem:indwitness}
Let $Z$ be a finite abelian group, $(D_1,\dots,D_m)$ an independent family of subgroups of $Z$, $m\ge1$, and $f\colon Z\to\D$. There are $a_1,\dots,a_m\colon Z\to\D$, with $a_j$ invariant under translation by $D_j$, such that
\[\E_{y\in Z}f(y)\prod_{j=1}^ma_j(y)\ \text{ is real and }\ \ge\|f\|^{2^m}_{D_1,\dots,D_m}.\]
Given a total order on $Z$, the proof below determines $(a_1,\dots,a_m)$ as a function of $f$. We call it the \emph{tuple of witnesses} of $f$ for $(D_1,\dots,D_m)$.
\end{lemma}

\begin{proof}
Let $D:=D_1+\dots+D_m$. By independence, every $y\in D$ can be written in only one way as $y=h_1+\dots+h_m$ with $h_j\in D_j$, and we put $\mathrm{pr}_j(y):=h_j$. The maps $\mathrm{pr}_j\colon D\to D_j$ are homomorphisms. For fixed $x\in Z$, the map $(h_1,\dots,h_m)\mapsto y:=x+h_1+\dots+h_m$ is a bijection from $D_1\times\dots\times D_m$ onto the coset $x+D$, with inverse $h_j=\mathrm{pr}_j(y-x)$. For $\eps\in\{0,1\}^m$, $\eps\ne(1,\dots,1)$, let $j(\eps)$ be the least $j$ with $\eps_j=0$. For $y\in x+D$ put
\[b^x_j(y):=\prod_{\eps\ne(1,\dots,1):\ j(\eps)=j}\cj^{\,m-|\eps|}f\Bigl(x+\sum_{l:\,\eps_l=1}\mathrm{pr}_l(y-x)\Bigr).\]
Then $|b^x_j|\le1$. Moreover, $b^x_j$ is invariant under the translations of $y$ by $D_j$, since $\eps_j=0$ in each factor and $\mathrm{pr}_l(y+e-x)=\mathrm{pr}_l(y-x)$ for $e\in D_j$ and $l\ne j$. In the expansion of $\Delta_{h_1}\cdots\Delta_{h_m}f(x)$ above, with $h_l=\mathrm{pr}_l(y-x)$, the factor with $\eps=(1,\dots,1)$ is $f(y)$, and the other factors are grouped into the $b^x_j(y)$. Hence $\|f\|^{2^m}_{D_1,\dots,D_m}=\E_{x\in Z}\Phi(x)$ with
\[\Phi(x):=\E_{y\in x+D}f(y)\prod_{j=1}^mb^x_j(y).\]
We group the points $x$ according to the cosets $C$ of $D$, which all have $|D|$ elements. Thus $\|f\|^{2^m}_{D_1,\dots,D_m}\le\E_C\max_{x\in C}|\Phi(x)|$, where the average is over the cosets of $D$. For each coset $C$ let $x_C$ be the least element of $C$, in the given order on $Z$, at which $|\Phi|$ attains its maximum on $C$. Let $\omega_C:=\overline{\Phi(x_C)}/|\Phi(x_C)|$ if $\Phi(x_C)\ne0$, and $\omega_C:=1$ otherwise. Thus $\omega_C\Phi(x_C)=|\Phi(x_C)|$. On $C$ put $a_1:=\omega_Cb^{x_C}_1$ and $a_j:=b^{x_C}_j$ for $j\ge2$. Translations by $D_j$ preserve each coset of $D$. Hence $a_j$ is invariant under translation by $D_j$, and
\[\E_{y\in Z}f(y)\prod_{j=1}^ma_j(y)=\E_C\,\omega_C\Phi(x_C)=\E_C|\Phi(x_C)|\ge\|f\|^{2^m}_{D_1,\dots,D_m}.\qedhere\]
\end{proof}

For families which are not independent there is no such statement. For instance, for the three directions of $W_n$ the phases $\e(B(x,y))$ are obstructions (Proposition~\ref{prop:heis}).

\subsection{Setting}\label{ssec:setting}
Fix an integer $k\ge1$. As in \S\ref{sec:sampling}, $V=\F_p^\omega$, $\F_p^t\subseteq V$ is the span of $e_1,\dots,e_t$, and $V_n=\F_p^n$. In this section we put
\[\Gamma:=V\otimes\F_p^k\cong V^k,\qquad W_n:=V_n\otimes\F_p^k\cong V_n^k,\]
where $a\otimes w$ corresponds to $(w_1a,\dots,w_ka)$. We give $W_n$ the uniform probability measure. For $k=2$, $\Gamma$ is the group $G$ of \S\ref{ssec:ergodicinverse}, and $W_n$ is the group $V_n\times V_n$ of \S\ref{sec:intro}. For a subspace $K\le\F_p^k$ put
\[H_K:=V\otimes K\le\Gamma,\qquad Q_t(K):=\F_p^t\otimes K\le H_K,\qquad H^{(n)}_K:=V_n\otimes K\le W_n .\]
The finite subgroups $Q_t(K)$ increase with $t$ and exhaust $H_K$. Moreover, $H_K+H_{K'}=H_{K+K'}$. For $0\ne v\in\F_p^k$, the subgroup $H_{\F_pv}=\{(v_1g,\dots,v_kg):g\in V\}$ is the direction of $v$ as in \cite[Example~7.8]{partI}. For $k=2$, the directions of $(1,0)$, $(0,1)$ and $(1,-1)$ are $T$, $S$ and $R$, and the corresponding subgroups $H^{(n)}_{K}$ of $W_n$ are the directions $T$, $S$, $R$ of \eqref{eq:directions}. A \emph{frame of subspaces} is a tuple $\lambda=(K_1,\dots,K_m)$, $m\ge1$, of non-zero subspaces of $\F_p^k$. We put $|\lambda|:=m$ and $H_\lambda:=(H_{K_1},\dots,H_{K_m})$, and we call $\lambda$ \emph{independent} if $w_1+\dots+w_m=0$ with $w_i\in K_i$ implies $w_1=\dots=w_m=0$. For $f\colon W_n\to\C$ let $\|f\|_\lambda:=\|f\|_{H^{(n)}_{K_1},\dots,H^{(n)}_{K_m}}$ be the box norm of $f$ along the subgroups $H^{(n)}_{K_i}$ of $W_n$.

For $\bv\in V_n^\N$ let $\iota_\bv\colon\Gamma\to W_n$ be the homomorphism with $\iota_\bv(a\otimes w)=(a\cdot\bv)\otimes w$. In coordinates, $\iota_\bv(g^{(1)},\dots,g^{(k)})=(g^{(1)}\cdot\bv,\dots,g^{(k)}\cdot\bv)$. For $k=2$ this is the map $\iota_\bv$ of \S\ref{sec:sampling}. Clearly
\begin{equation}\label{eq:iotaLambda}
\iota_\bv(H_K)\subseteq H^{(n)}_K\qquad(K\le\F_p^k),
\end{equation}
and the restriction of $\iota_\bv$ to $Q_t(\F_p^k)$ depends only on $v_1,\dots,v_t$.

\begin{lemma}[Independence]\label{lem:indep}
For a frame of subspaces $\lambda=(K_1,\dots,K_m)$ and $n\ge1$ the following are equivalent. \textup{(a)} The frame $\lambda$ is independent. \textup{(b)} The family $H_\lambda$ of subgroups of $\Gamma$ is independent. \textup{(c)} The family $(H^{(n)}_{K_1},\dots,H^{(n)}_{K_m})$ of subgroups of $W_n$ is independent.
\end{lemma}

\begin{proof}
Let $\lambda$ be independent. Then every element of $K_1+\dots+K_m$ can be written in only one way as $w_1+\dots+w_m$ with $w_i\in K_i$, and $P_j(w_1+\dots+w_m):=w_j$ defines a linear map $P_j\colon K_1+\dots+K_m\to K_j$. For $g_i\in V\otimes K_i$, $(\id_V\otimes P_j)(g_i)$ is $g_i$ if $i=j$ and $0$ otherwise. Hence $\sum_ig_i=0$ implies $g_j=0$ for every $j$. This proves (b), and the same argument with $V_n$ in place of $V$ proves (c). If $\lambda$ is not independent, there are $w_i\in K_i$, not all zero, with $\sum_iw_i=0$. For a non-zero $u$ in $V$, respectively in $V_n$, the elements $u\otimes w_i$ of $H_{K_i}$, respectively of $H^{(n)}_{K_i}$, are not all zero and have sum $0$.
\end{proof}

Let $\lambda=(K_1,\dots,K_d)$ be a frame of subspaces and $\fr:=H_\lambda=(H_1,\dots,H_d)$. For $\emptyset\ne B\subseteq[d]$ put $K_B:=\sum_{i\in B}K_i$, so that $H_B=H_{K_B}$. Let $\Pi_\lambda$ be the finite set of the independent frames of subspaces $(K_{B_1},\dots,K_{B_m})$ with $m\ge2$, $B_1,\dots,B_m\subseteq[d]$ non-empty and pairwise disjoint, and $\min B_1<\dots<\min B_m$. By Lemma~\ref{lem:indep}, the independent families $(H_{B_1},\dots,H_{B_m})$ of \cite[Definition~7.6]{partI} are, up to the order of their members, the families $H_\pi$ with $\pi\in\Pi_\lambda$.

For every $n$ we fix a total order on $W_n$. Let $\pi=(K_1,\dots,K_m)$ be an independent frame of subspaces and $f\colon W_n\to\D$. By Lemma~\ref{lem:indep}, the family $(H^{(n)}_{K_1},\dots,H^{(n)}_{K_m})$ is independent. Let $(w^\pi_1f,\dots,w^\pi_mf)$ be the tuple of witnesses of $f$ for it (Lemma~\ref{lem:indwitness}). Thus $w^\pi_if\colon W_n\to\D$ is invariant under translation by $H^{(n)}_{K_i}$, and
\begin{equation}\label{eq:genwitness}
\E_{z\in W_n}f(z)\prod_{i=1}^m(w^\pi_if)(z)\ \text{ is real and }\ \ge\|f\|_\pi^{2^m}.
\end{equation}

\subsection{The construction}\label{ssec:construction}
Fix a finite set $\cD$ of frames of subspaces and a subset $\Pi\subseteq\cD$ of independent frames with at least two members each. Put
\[m_*:=\max\bigl(\{2\}\cup\{|\lambda|:\lambda\in\cD\}\bigr),\qquad C_*:=1+m_*|\cD| .\]
We use the construction of \S\S\ref{ssec:alphabet}--\ref{ssec:limit} with the following changes. In them, $\cD$ and $\Pi$ take the place of the sets denoted in the same way in \S\S\ref{ssec:alphabet} and~\ref{ssec:accurate}.
\begin{enumerate}[label=\textup{(\arabic*)},leftmargin=*]
\item\label{it:group} \emph{Group and depth.} The group $G=V\oplus V$ is replaced by $\Gamma$, and $\iota_\bv$ is the map of \S\ref{ssec:setting}. For $g\in\Gamma$, $m(g)$ is the least $t\ge0$ with $g\in Q_t(\F_p^k)=(\F_p^t)^k$.
\item\label{it:alphabet} \emph{Alphabet.} In Definition~\ref{def:alphabet}, $\sL_{j+1}$ is the union of $\sL_j$ and of the set of the triples $\ell^{\pi,i}_E:=(\pi,i,E)$ with $\pi\in\Pi$, $1\le i\le|\pi|$ and $E$ an expression over $\sL_j$. The rest of Definition~\ref{def:alphabet} is unchanged, with $\dep(\ell^{\pi,i}_E):=\dep(E)$. The sets $\sL$ and $\sE$ are countable, as $\Pi$ is finite.
\item\label{it:interp} \emph{Interpretation.} In Definition~\ref{def:interpretation} we put $(\ell^{\pi,i}_E)_{f,\bv}:=w^\pi_i(E_{f,\bv})$. Lemma~\ref{lem:interpretation}(a) holds with the same proof. Part (b) is replaced by the following consequence of \eqref{eq:genwitness}. \emph{For $\pi=(K_1,\dots,K_m)\in\Pi$ and $E\in\sE$, the function $(\ell^{\pi,i}_E)_{f,\bv}$ is invariant under translation by $H^{(n)}_{K_i}$, and $\E_{z\in W_n}E_{f,\bv}(z)\prod_{i=1}^m(\ell^{\pi,i}_E)_{f,\bv}(z)$ is real and $\ge\|E_{f,\bv}\|^{2^m}_\pi$.}
\item\label{it:scales} \emph{Tests and scales.} Definition~\ref{def:test} and Lemma~\ref{lem:onetest} hold, with the same proofs, for the group $W_n$ of \S\ref{ssec:setting}. In this section we call the integer $d$ of Definition~\ref{def:test} the \emph{dimension} of the test, and the integers $m_0<m$ its \emph{lower} and its \emph{upper scale}. The dimension is arbitrary there. We replace the scales $s_r$ of Proposition~\ref{prop:scales} by the scales $t_r$ given by $t_0:=0$ and
\[t_r:=t_{r-1}+\bigl\lceil\log_p\bigl(10\,p^{2k}C_*\,r^{m_*+2}\,2^r\bigr)\bigr\rceil\qquad(r\ge1).\]
In \S\S\ref{ssec:accurate}--\ref{ssec:limit}, $t_r$ takes the place of $s_r$. \emph{If, for each $r\ge1$, $\sT_r$ is a set of at most $C_*r^{m_*}$ tests of dimension at most $k$, with upper scale $t_r$ and lower scale at most $t_{r-1}$, then for every $n\ge1$ and every $f\colon W_n\to\D$ there is $\bv\in V_n^\N$ which, for every $r\ge1$, passes every test in $\sT_r$ for $f$ with tolerance $r^{-2}$.} Indeed, let $\bv$ be random. By Lemma~\ref{lem:onetest}, a given test in $\sT_r$ fails with probability at most $5p^{2k}r^2p^{-(t_r-t_{r-1})}\le(2C_*r^{m_*}2^r)^{-1}$. Hence some test in $\sT_r$ fails with probability at most $2^{-r-1}$, and some test in $\bigcup_r\sT_r$ fails with probability at most $\frac12$.
\item\label{it:tests} \emph{The tests $\sT_r$.} Let $\sE_r$ and $r(E)$ be as in \S\ref{ssec:accurate}. For $\lambda=(K_1,\dots,K_m)\in\cD$, integers $1\le r_1<\dots<r_m$, $\varphi\colon W_n\to\D$ and $\bv\in V_n^\N$, the \emph{sampled box average} is
\begin{equation}\label{eq:gensampled}
A^\lambda_{r_1,\dots,r_m}(\varphi;\bv):=\E_{h_1\in Q_{t_{r_1}}(K_1)}\cdots\E_{h_m\in Q_{t_{r_m}}(K_m)}\E_{z\in W_n}\Delta_{\iota_\bv(h_1)}\cdots\Delta_{\iota_\bv(h_m)}\varphi(z).
\end{equation}
For each subspace $K$ we fix a basis $(b_l)_{1\le l\le\dim K}$ (for $K=\F_p^k$ the standard basis), and we identify $V_n^{\dim K}$ with $H^{(n)}_K$ by $(u_l)_l\mapsto\sum_lu_l\otimes b_l$. Then, for every $t\ge0$, $a\mapsto\sum_la_l\otimes b_l$ is a bijection from $(\F_p^t)^{\dim K}$ onto $Q_t(K)$, under which $a\cdot\bv\in V_n^{\dim K}$ corresponds to $\iota_\bv(\sum_la_l\otimes b_l)$. The set $\sT_r$ consists of the following tests.
\begin{itemize}[leftmargin=2.8em]
\item[(T1)] For each $E\in\sE_r$: the test of dimension $k$ with lower scale $t_{r-1}$ and upper scale $t_r$ given by $\Psi_{f;\bv}(z;w):=E_{f,\bv}(z+w)$ for $w\in V_n^k=W_n$.
\item[(T2)] For each $\lambda=(K_1,\dots,K_m)\in\cD$, each $j\in[m]$, all integers $1\le r_1<\dots<r_j=r$ and each $E\in\sE_{r_1}$: the test of dimension $\dim K_j$ with lower scale $t_{r_{j-1}}$, where $r_0:=r_1-1$, and upper scale $t_r$ given, for $g\in V_n^{\dim K_j}=H^{(n)}_{K_j}$, by
\[\Psi_{f;\bv}(z;g):=\E_{h_1,\dots,h_{j-1}}\E_{g_{j+1},\dots,g_m}\bigl[\Delta_{\iota_\bv(h_1)}\cdots\Delta_{\iota_\bv(h_{j-1})}\Delta_g\Delta_{g_{j+1}}\cdots\Delta_{g_m}E_{f,\bv}\bigr](z),\]
where $h_i$ ranges over $Q_{t_{r_i}}(K_i)$ for $i<j$ and $g_i$ over $H^{(n)}_{K_i}$ for $i>j$.
\end{itemize}
As in Lemma~\ref{lem:accurate}(i), these are tests of dimension at most $k$, with upper scale $t_r$ and lower scale at most $t_{r-1}$. There are at most $r$ tests (T1) and at most $|\cD|\cdot m_*\cdot r^{m_*-1}\cdot r$ tests (T2). Hence $|\sT_r|\le C_*r^{m_*}$. We call $\bv$ \emph{accurate} for $f$ if, for every $r\ge1$, it passes every test in $\sT_r$ for $f$ with tolerance $r^{-2}$. By \ref{it:scales}, accurate sequences exist. Lemma~\ref{lem:consequences} holds with the same proof, in the following form. \emph{If $\bv$ is accurate for $f$, $E\in\sE$, $\varphi:=E_{f,\bv}$ and $r\ge r(E)$, then}
\begin{itemize}[leftmargin=3.2em]
\item[(A1$'$)] $\E_{z\in W_n}\bigl|\E_{g\in Q_{t_r}(\F_p^k)}\varphi(z+\iota_\bv(g))-\E_{W_n}\varphi\bigr|\le1/r$,
\item[(A2$'$)] $\bigl|A^\lambda_{r_1,\dots,r_m}(\varphi;\bv)-\|\varphi\|^{2^m}_\lambda\bigr|\le m/r_1$ for every $\lambda\in\cD$, $m=|\lambda|$, and all integers $r(E)\le r_1<\dots<r_m$.
\end{itemize}
\item\label{it:limit} \emph{The limit.} Let $\bOm:=(\D^\sL)^\Gamma$, with the shifts $(\tau_h\zeta)(g):=\zeta(g+h)$ for $h\in\Gamma$. We define $\xi_\ell$, $\Xi_E$, $\zeta_z$ and $\mu_{f,\bv}$ as in Definition~\ref{def:universal}, with $\Gamma$ in place of $G$. Thus $\zeta_z(g)_\ell=\ell_{f,\bv}(z+\iota_\bv(g))$ and $\mu_{f,\bv}=\E_{z\in W_n}\delta_{\zeta_z}$. The correspondence identities \eqref{eq:corr} hold, and so does Lemma~\ref{lem:density}. Given $n_j\ge1$ and $f_j\colon W_{n_j}\to\D$ for $j\ge1$, we choose $\bv^{(j)}$ accurate for $f_j$, and we define $\mu_j$, $E^{(j)}$, $\ell^{(j)}$, $J$, $\mu$, $f_\infty$ and $E_\sff$ as in Construction~\ref{con:limit}. Then $\mu$ is $\Gamma$-invariant, and $X:=(\bOm,\mu)$, with the action $h\mapsto\tau_h$, is a $\Gamma$-system. Moreover, $f_\infty=\Xi_{E_\sff}$ and $E_\sff^{(j)}=f_j$.
\end{enumerate}

\subsection{The limit system}\label{ssec:genlimit}

\begin{proposition}[Ergodicity and box norms]\label{prop:genlimit}
In the construction of \S\ref{ssec:construction} the following hold.
\begin{enumerate}[label=\textup{(\alph*)}]
\item $\Gamma$ acts ergodically on $X$.
\item For every frame of subspaces $\lambda$, $m:=|\lambda|$, and all measurable $F,F'\colon\bOm\to\D$, we have $\bigl|\tn F^{2^m}_{H_\lambda}-\tn{F'}^{2^m}_{H_\lambda}\bigr|\le2^m\|F-F'\|_{L^1(\mu)}$.
\item For every $E\in\sE$ and every $\lambda\in\cD$ we have $\lim_{j\to\infty,\,j\in J}\|E^{(j)}\|_\lambda=\tn{\Xi_E}_{H_\lambda}$. In particular, $\tn{f_\infty}_{H_\lambda}=\lim_{j\in J}\|f_j\|_\lambda$.
\end{enumerate}
\end{proposition}

\begin{proof}
Part (b) is Corollary~\ref{cor:lipschitz}, since each $H_{K_i}$ is the union of the increasing finite subgroups $Q_t(K_i)$, $t\ge0$. Part (a) is proved as Lemma~\ref{lem:ergodic}, with the finite subgroups $Q_{t_r}(\F_p^k)$, which increase and exhaust $\Gamma$, in place of $\F_p^{s_r}\oplus\F_p^{s_r}$, and with (A1$'$) in place of (A1).

Part (c) is proved as Lemma~\ref{lem:limitnorms}. Fix $E$ and $\lambda=(K_1,\dots,K_m)\in\cD$, and put $\iota_j:=\iota_{\bv^{(j)}}$. By \eqref{eq:corr},
\[(\Delta_{h_1}\cdots\Delta_{h_m}\Xi_E)(\zeta_z)=(\Delta_{\iota_j(h_1)}\cdots\Delta_{\iota_j(h_m)}E^{(j)})(z)\qquad(h_1,\dots,h_m\in\Gamma,\ z\in W_{n_j}).\]
Hence the average
\[A^{\rm erg}_{r_1,\dots,r_m}:=\E_{h_1\in Q_{t_{r_1}}(K_1)}\cdots\E_{h_m\in Q_{t_{r_m}}(K_m)}\int_{\bOm}\Delta_{h_1}\cdots\Delta_{h_m}\Xi_E\,d\mu,\]
whose integrand is continuous, is the limit along $J$ of $A^\lambda_{r_1,\dots,r_m}(E^{(j)};\bv^{(j)})$. Let $L^+$ and $L^-$ be the upper and lower limits of $\|E^{(j)}\|^{2^m}_\lambda$ as $j\to\infty$ in $J$. By (A2$'$), $|A^{\rm erg}_{r_1,\dots,r_m}-L^\pm|\le m/r_1$ for all $r(E)\le r_1<\dots<r_m$. By definition, $A^{\rm erg}_{r_1,\dots,r_m}=I_{\Xi_E}(t_{r_1},\dots,t_{r_m})$, where $I_{\Xi_E}$ is the quantity of Lemma~\ref{lem:iterated} for the subgroups $H_{K_1},\dots,H_{K_m}$ and the finite subgroups $Q_\cdot(K_1),\dots,Q_\cdot(K_m)$. The rest of the proof of Lemma~\ref{lem:limitnorms} applies verbatim, since $(t_r)$ is strictly increasing. For the last assertion we take $E=E_\sff$.
\end{proof}

\begin{lemma}[The limit system is quasirandom for the families in $\Pi$]\label{lem:corrQR}
Let $\pi=(K_1,\dots,K_m)\in\Pi$, and let $\cY_\pi:=\cI(H_{K_1})\vee\dots\vee\cI(H_{K_m})$, the invariant factors being those of $X$. Then
\begin{equation}\label{eq:corrineq}
\tn F^{2^m}_{H_\pi}\le\|\E(F\mid\cY_\pi)\|_{L^1(\mu)}\qquad\text{for every measurable }F\colon\bOm\to\D.
\end{equation}
Moreover, $Z_{H_\pi}(X)=\cY_\pi$. In other words, $X$ is $(H_{K_1},\dots,H_{K_m})$-QR.
\end{lemma}

\begin{proof}
We first prove \eqref{eq:corrineq} for $F=\Xi_E$ with $E\in\sE$. Let $i\in[m]$, let $\alpha_i:=\xi_{\ell^{\pi,i}_E}$, a continuous function $\bOm\to\D$, and let $h\in H_{K_i}$. The set $\bOm_h:=\{\zeta\in\bOm:\ \zeta(h)_{\ell^{\pi,i}_E}=\zeta(0)_{\ell^{\pi,i}_E}\}$ is closed. For $j\in J$ and $z\in W_{n_j}$ we have $\zeta_z(h)_{\ell^{\pi,i}_E}=(\ell^{\pi,i}_E)^{(j)}(z+\iota_j(h))$ and $\zeta_z(0)_{\ell^{\pi,i}_E}=(\ell^{\pi,i}_E)^{(j)}(z)$. Moreover, $\iota_j(h)\in H^{(n_j)}_{K_i}$ by \eqref{eq:iotaLambda}, and $(\ell^{\pi,i}_E)^{(j)}$ is invariant under translation by $H^{(n_j)}_{K_i}$ by \ref{it:interp}. Hence $\zeta_z\in\bOm_h$. Thus $\mu_j(\bOm_h)=1$ for $j\in J$, and $\mu(\bOm_h)\ge\limsup_{j\in J}\mu_j(\bOm_h)=1$, as $\bOm_h$ is closed. Since $\alpha_i(\tau_h\zeta)=\zeta(h)_{\ell^{\pi,i}_E}$, this says that $\alpha_i\circ\tau_h=\alpha_i$ $\mu$-almost everywhere. This holds for every $h$ in the countable group $H_{K_i}$. Hence $\alpha_i$ agrees $\mu$-almost everywhere with an $H_{K_i}$-invariant function, that is, $\alpha_i$ is $\cI(H_{K_i})$-measurable. Therefore $\alpha:=\alpha_1\cdots\alpha_m$ is $\cY_\pi$-measurable and bounded by one. By \eqref{eq:corr} and \ref{it:interp},
\[\int_{\bOm}\Xi_E\,\alpha\,d\mu_j=\E_{z\in W_{n_j}}E^{(j)}(z)\prod_{i=1}^m(\ell^{\pi,i}_E)^{(j)}(z)\ \ge\ \|E^{(j)}\|^{2^m}_\pi\qquad(j\in J).\]
As $j\to\infty$ in $J$, the left side tends to $\int\Xi_E\,\alpha\,d\mu$, since $\Xi_E\alpha$ is continuous. The right side tends to $\tn{\Xi_E}^{2^m}_{H_\pi}$ by Proposition~\ref{prop:genlimit}(c), since $\pi\in\Pi\subseteq\cD$. Hence $\int\Xi_E\,\alpha\,d\mu$ is real, and
\[\tn{\Xi_E}^{2^m}_{H_\pi}\le\int\Xi_E\,\alpha\,d\mu=\int\E(\Xi_E\mid\cY_\pi)\,\alpha\,d\mu\le\|\E(\Xi_E\mid\cY_\pi)\|_{L^1(\mu)}.\]
Now let $F\colon\bOm\to\D$ be measurable and $\eta>0$. By Lemma~\ref{lem:density} there is $E\in\sE$ with $\|F-\Xi_E\|_{L^1(\mu)}\le\eta$. By Proposition~\ref{prop:genlimit}(b) and the $L^1$-contractivity of conditional expectation,
\[\tn F^{2^m}_{H_\pi}\le\tn{\Xi_E}^{2^m}_{H_\pi}+2^m\eta\le\|\E(\Xi_E\mid\cY_\pi)\|_{L^1(\mu)}+2^m\eta\le\|\E(F\mid\cY_\pi)\|_{L^1(\mu)}+(2^m+1)\eta.\]
Letting $\eta\to0$ gives \eqref{eq:corrineq}.

By Proposition~\ref{prop:TZ}(d), $\cY_\pi\subseteq Z_{H_\pi}(X)$. Let $F$ be bounded and $Z_{H_\pi}(X)$-measurable, and put $F':=F-\E(F\mid\cY_\pi)$. Then $F'$ is $Z_{H_\pi}(X)$-measurable and $\E(F'\mid\cY_\pi)=0$. Hence \eqref{eq:corrineq}, applied to $cF'$ with $c>0$ so small that $|cF'|\le1$, gives $\tn{F'}_{H_\pi}=0$. By Proposition~\ref{prop:TZ}(d), $\E(F'\mid Z_{H_\pi}(X))=0$, that is, $F'=0$. Thus $F$ is $\cY_\pi$-measurable, and $Z_{H_\pi}(X)=\cY_\pi$.
\end{proof}

\begin{theorem}[Hypothesis (Q) for the limit systems]\label{thm:corrQ}
Let $\lambda=(K_1,\dots,K_d)$ be a frame of subspaces of $\F_p^k$, for instance $K_i=\F_pv_i$ with non-zero $v_1,\dots,v_d\in\F_p^k$, and let $\fr:=H_\lambda$. Carry out the construction of \S\ref{ssec:construction} with $\Pi:=\Pi_\lambda$ and $\cD:=\Pi_\lambda\cup\{\lambda\}$, for functions $f_j\colon W_{n_j}\to\D$. Then $\Gamma$ acts ergodically on $X$, $(X,\fr)$ satisfies hypothesis \textup{(Q)} of \cite[Definition~7.6]{partI}, and $\tn{f_\infty}_\fr=\lim_{j\in J}\|f_j\|_\lambda$.
\end{theorem}

\begin{proof}
The first and the last assertions are Proposition~\ref{prop:genlimit}(a) and~(c). Let $(H_{B_1},\dots,H_{B_m})$ be an independent family as in \cite[Definition~7.6]{partI}. Box factors and joins of invariant factors do not depend on the order of the members of a family (Proposition~\ref{prop:TZ}(a),(d)). Hence we may assume that $\min B_1<\dots<\min B_m$. By Lemma~\ref{lem:indep} and $H_{B_j}=H_{K_{B_j}}$, the frame $\pi:=(K_{B_1},\dots,K_{B_m})$ is independent. Thus $\pi\in\Pi_\lambda=\Pi$, and $X$ is $(H_{B_1},\dots,H_{B_m})$-QR by Lemma~\ref{lem:corrQR}, since $H_\pi=(H_{B_1},\dots,H_{B_m})$.
\end{proof}

\begin{corollary}[Directions in general position]\label{cor:corrgp}
In Theorem~\ref{thm:corrQ}, suppose that $d=k+1\ge3$, that $K_i=\F_pv_i$, and that any $k$ of the vectors $v_1,\dots,v_d$ form a basis of $\F_p^k$. Then $Z_\fr(X)$ is isomorphic over $Y:=\cI(H_1)\vee\dots\vee\cI(H_d)$ to an ergodic skew product $Y\times_\rho U$ with $U$ compact abelian, and $\chi\circ\rho$ is of type $\fr$ for every $\chi\in\widehat U$. This applies, for every $p$, to $e_1,e_2,e_3,e_1+e_2+e_3\in\F_p^3$, that is, to the box norm on $(\F_p^n)^3$ along the four directions $(g,0,0)$, $(0,g,0)$, $(0,0,g)$, $(g,g,g)$.
\end{corollary}

\begin{proof}
By \cite[Example~7.8]{partI}, applied with $V$ of exponent $p$, the frame $\fr$ is in general position of rank $k$. By Theorem~\ref{thm:corrQ}, $\Gamma$ acts ergodically on $X$ and $(X,\fr)$ satisfies (Q). Hence \cite[Corollary~7.9(c)]{partI} applies. For the example, note that the determinants of the matrices formed by any three of $e_1,e_2,e_3,e_1+e_2+e_3$ are $\pm1$.
\end{proof}

\begin{remark}\label{rem:corr}
(1) For $k=2$ and $\lambda=(\F_p(1,0),\F_p(0,1),\F_p(1,-1))$, the set $\Pi_\lambda$ consists of the three pairs of these lines, which correspond to the pairs of directions $(T,S)$, $(T,R)$, $(S,R)$. The construction of \S\ref{ssec:construction} is then essentially that of \S\S\ref{sec:sampling}--\ref{ssec:proofcomb}, with the witnesses of Lemma~\ref{lem:indwitness} in place of the corner witnesses, and Lemma~\ref{lem:corrQR} for the three pairs is the statement of Lemma~\ref{lem:magic}.

(2) Proposition~\ref{prop:return} holds for the frame $\lambda$ in place of $(T,S,R)$, with the same proof, using Proposition~\ref{prop:genlimit}(b),(c) in place of Corollary~\ref{cor:lipschitz} and Lemma~\ref{lem:limitnorms}. Thus a combinatorial inverse theorem for $\|\cdot\|_\lambda$ would follow from an ergodic inverse theorem with exact functions for the systems of Theorem~\ref{thm:corrQ}, together with a $99\%$ inverse theorem for $\|\cdot\|_\lambda$. In the situation of Corollary~\ref{cor:corrgp}, \cite[Corollary~7.9 and Theorem~8.2(iv)]{partI} reduce the former to the question whether $\chi\circ\rho$ is cohomologous to an exact cocycle of $Y$ for every $\chi\in\widehat U$. We do not address these questions here.
\end{remark}

\end{document}